\input  amstex
\input amsppt.sty
\magnification1200
\vsize=23.5truecm
\hsize=16.5truecm
\NoBlackBoxes

\def\supp{\operatorname{supp}}

\def\C{C^{\infty}}

\def\pr{\operatorname{pr}}

\def\H#1#2{H^{#1}(#2)}

\def\pr{\operatorname{pr}}

\def\rn{{\Bbb R}^n}
\def\rnp{{\Bbb R}^n_+}

\def\rnpm{\Bbb R^n_\pm}
\def\crnp{\overline{\Bbb R}^n_+}

\def\crnpm{\overline{\Bbb R}^n_\pm}
\def\comega{\overline\Omega }

\def\ang#1{\langle {#1} \rangle}

\def\H{\overline H}
\def\Op{\operatorname{Op}}
\def\Pfrac{\tsize\frac1{\raise 1pt\hbox{$\scriptstyle p$}}}
\def\pfrac{\frac1{\raise 1pt\hbox{$\scriptscriptstyle p$}}}
\def\Pfracc#1{\tsize\frac{#1}{\raise 1pt\hbox{$\scriptstyle p$}}}
\def\pfracc#1{\frac{#1}{\raise 1pt\hbox{$\scriptscriptstyle p$}}}

\def\simto{\overset\sim\to\rightarrow}

\def\Zfrac{\tsize\frac1{\raise 1pt\hbox{$\scriptstyle z$}}}
\def\zfrac{\frac1{\raise 1pt\hbox{$\scriptscriptstyle z$}}}

\def\rp{ \Bbb R_+}

\def\inj{\text{\rm i}}
\def\wA{\widetilde A}
\def\OP{\operatorname{OP}}
\def\N{\Bbb N}
\def\R{\Bbb R}
\def\C{\Bbb C}

\def\ol{\overline}
\def\SD{\Cal S}

\def\F{\Cal F}
\def\D{\Cal D}

\def\Pmi{P_{\min}}
\def\Pma{P_{\max}}
\def\wP{\widetilde P}
\def\rnen{{\Bbb R}^{n-1}}

\comment

\def\inj{\text{\rm i}}
\def\wA{\widetilde A}

\def\Op{\operatorname{Op}}
\def\pr{\operatorname{pr}}
\def\comega{\overline\Omega }
\def\simto{\overset\sim\to\rightarrow}
\def\ang#1{\langle {#1} \rangle}
\def\crnp{\overline{\Bbb R}^n_+}
\def\rn{{\Bbb R}^n}
\def\rnp{{\Bbb R}^n_+}
\def\rp{ \Bbb R_+}

\endcomment

\document

\topmatter
\title Extension theory for fractional-order operators
\endtitle
\author Gerd Grubb \endauthor
\affil
{Department of Mathematical Sciences, Copenhagen University,
Universitetsparken 5, DK-2100 Copenhagen, Denmark.
E-mail {\tt grubb\@math.ku.dk}}\endaffil
\rightheadtext{extension theory}
\abstract
The theory of extensions of elliptic differential operators, worked
out by Kre\u\i{}n '47, Vishik '52, Birman '56, Grubb '68, and further
developed in many works, is
generalized to treat $2a$-order even pseudodifferential operators $P$
(including the example $P=(-\Delta )^a$), $0<a<1$, on a smooth bounded
domain $\Omega \subset\rn$.
This leads to a representation of all possible boundary conditions for such
operators $P$.
The point is that  properties of realizations $\wP$ in $L_2(\Omega
)$, such as e.g.\ lower boundedness or regularity, are reflected in
properties of the corresponding operator over the boundary.

In particular, realizations  defined by
Neumann-type boundary conditions $\gamma _1^{a-1}u=C\gamma _0^{a-1}u$
with $C$ a differential or pseudodifferential operator of order 1 on
$\partial\Omega $ are analysed; here $\gamma _k^{a-1}u=\gamma
_k(u/\operatorname{dist}(x,\partial\Omega )^{a-1})$. It is shown
whether they are elliptic (with regularity of solutions), and lower
bounded.

Also resolvents $(\wP - \lambda )^{-1}$ are described, and 
Kre\u\i{}n resolvent formulas are established for general $\wP$.
\endabstract
\endtopmatter

\subhead 1. Introduction \endsubhead

For the fractional
Laplacian $(-\Delta )^a$ and its pseudodifferential generalizations, on a bounded domain $\Omega \subset \rn$,
$a\in (0,1)$, it is of interest to characterise the
realizations of the operator by boundary conditions, in such a way
that properties of the realizations  can be read off, similarly to the
classical extension theory for strongly elliptic differential operators developed through works of Kre\u\i{}n
\cite{K47}, Vishik \cite{V52}, Birman \cite{B56} and Grubb
\cite{G68}--\cite{G74} and more. The point of departure in those works (take the
symmetric case) is to set up three closed, densely defined, unbounded operators
 $A_0$, $A_1$ and $A_\gamma $ in a Hilbert space $H$, such that
$$
A_0 \subset A_\gamma \subset A_1,\tag1.1
$$
$A_0$ and $A_1$ are adjoints, and $A_\gamma $ is selfadjoint
invertible. For simplicity of the notation, $A_1 u$ is written
$Au$. Then one studies the realizations, namely the linear operators $\widetilde A$ satifying
$A_0\subset \wA\subset A_1$; denote this operator family $\Cal
M$. Denote by $\Cal M_c$ the family of closed operators in $\Cal M$.

For a second-order strongly elliptic symmetric differential operator
$A$ (with smooth coefficients) on a bounded smooth open set $\Omega
\subset \rn$, studied in the abovementioned works with $H=L_2(\Omega )$, one takes as $A_1$ the {\it
maximal operator} $A_{\max}$, acting like $A $ and with domain defined
in the distribution sense:
$$
D(A_{\max})=\{u\in L_2(\Omega )\mid A u\in L_2(\Omega )\}.\tag1.2
$$
This means that $A_{\max}$ is the adjoint of the operator $A_{00}$
acting like $A$ and with domain $D(A_{00})=C_0^\infty (\Omega
)$. $A_{00}$ is closable since $A_{00}\subset A_{\max}$; the closure
is the {\it minimal operator} $A_{\min}=\overline{A_{00}}$, and
$A_{\min}=A^*_{\max}$. $A_{\min}$ serves as $A_0$. As $A_\gamma $ one can take the Dirichlet
realization of $A$; the operator with domain consisting of the
functions  $u\in D(A_{\max})$ with $\gamma _0u=0$ ($\gamma
_0u=u|_{\partial\Omega }$); here one assumes that $0$ is not an eigenvalue. It is classically known that the latter domains are
described by Sobolev spaces:
$$
\aligned
%D(A_{\max})&=\{u\in L_2(\Omega )\mid u\in L_2(\Omega )\},\\
D(A_{\min})&=H^2_0(\Omega ),\\
D(A_\gamma )&=H^2(\Omega )\cap
H^1_0(\Omega ).
\endaligned\tag1.3
$$

For fractional-order operators $P$ such as $(-\Delta )^{a}$, the first
step in a systematic extension theory would be to find the appropriate
analogues of these choices.

\comment
For the Laplace operator $A=-\Delta $ in $H=L_2(\Omega )$, one takes
$A_1=A_{\max}$, $A_0=A_{\min}$, acting like $-\Delta $ and with domains
$$
\aligned
D(A_{\max})&=\{u\in L_2(\Omega )\mid \Delta u\in L_2(\Omega )\},\\
D(A_{\min})&=H^2_0(\Omega ),\\
D(A_\gamma )&=H^2(\Omega )\cap
H^1_0(\Omega );
\endaligned\tag1.2
$$
 here $A_\gamma $ is the realization defined by the homogeneous
 Dirichlet condition, it is positive definite. (A recent text
 recalling the idea of defining
 maximal and minimal operators for a differential operator $A$ is in the textbook \cite{G09, Sect.\ 4.1}; it will be applied to the
 pseudodifferential operator $P=(1-\Delta )^a$ further below.)
\endcomment

Before going into that, let us recall a few basic elements of the
well-known abstract  theory for the setting (1.1).
% in $H=L_2(\Omega )$ at
%at length, but recall a few basic elements:
Denote by $Z(B)$ resp.\ $R(B)$ the nullspace resp.\ the range of an
 operator $B$. With the nullspace  $Z(A_1)=\{u\in D(A_1)\mid
 A_1 u=0\}$, it is easily checked that
$$
D(A_1)=D(A_\gamma )\dotplus Z(A_1),\text{ and }H=R(A_0)\oplus Z(A_1),\tag1.4
$$
a direct sum resp.\ an orthogonal direct sum. Using the decomposition
of the elements $u\in D(A_1)$,
$$
u=u_\gamma +u_\zeta =\operatorname{pr}_\gamma  u+\operatorname{pr}_\zeta u
,\quad u_\gamma \in D(A_\gamma ),\;  u_\zeta \in Z(A_1),\tag1.5
$$
one has an ``abstract Green's formula'' for $u,v\in D(A_1)$:
$$
(Au,v)-(u,Av)=(Au,v_\zeta )-(u_\zeta ,Av)=((Au)_Z,v_\zeta )-(u_\zeta ,(Av)_Z);\tag1.6
$$
for the first equality sign the selfadjointness of $A_\gamma $ is
used; for the second equality sign we have replaced $Au$ and $Av$ by
their orthogonal projections to $Z(A_1)$, denoted $(Au)_Z$,
$(Av)_Z$. When $X$ is a closed subspace of $H$, we denote the
orthogonal projection to $X$ by $\operatorname{pr}_X$, writing
$\operatorname{pr}_Xu=u_X$. The adjoint of $\operatorname{pr}_X$ is
the injection $\inj_X\colon X\hookrightarrow H$.
A recent introduction to the abstract theory is given in \cite{G09,
Ch.\ 13}, a survey of the full theory is found in \cite{G12}, with further
details in a joint work \cite{BGW09} with Malcolm Brown and Ian Wood.

The fundamental observation derived from (1.6) is that 
the closed operators $\widetilde A\in \Cal M$ are in a 1-1
correspondence with the closed, densely defined operators $T\colon D(T)\subset V\to W$, where $V$ and $W$ are closed subspaces of
$Z(A_1)$. The following is shown in \cite{G68} (and reproduced e.g.\
in \cite{G09, Ch.\ 13}):
%and $T$ is a closed, densely defined operator from $V$ to $W$.   

\proclaim{Theorem 1.1} There is a {\rm 1-1}
correspondence between the  operators $\widetilde A\in \Cal M_c$
and  the  sets $\{T,V,W\}$, where $V$ and $W$ are closed subspaces of
$Z(A_1)$ and $T$ is a closed, densely defined operator from $V$ to
$W$.
The correspondence is such that for $\widetilde A\in \Cal M_c$,
the operator $T\colon V\to W$ is determined by
$$
\aligned
D(T)&=\operatorname{pr}_\zeta D(\widetilde A), \; V=\overline{D(T)},\;
W=\ol{\operatorname{pr}_\zeta D(\widetilde A^*)},\\
T&\text{ maps $u_\zeta $ to }(Au)_W;
\endaligned \tag1.7
$$
and in the converse direction, when $T\colon V\to W$ is given,
$\widetilde A$ is determined by
$$
D(\widetilde A)=\{u\in D(A_1)\mid u_\zeta \in D(T), (Au)_W=Tu_\zeta \}.\tag1.8
$$
\endproclaim

When  $\wA\in \Cal M_c$ corresponds to $T \colon V\to W$,
then $\wA^*$ corresponds analogously to $T^*\colon W\to V$. There holds
$
Z(\wA)=Z(T)$, $ R(\wA)=R(T)+(H\ominus W)$. The mapping 
$\wA\colon D(\wA)\to H$ is bijective if and only if $T\colon D(T)\to W$ is so, and then 
$$\wA^{-1}=A_\gamma
^{-1}+\inj_{V }T^{-1}\pr_W.\tag1.9$$

When  $V\subset W$,
$$
(Au,v)=(Au_\gamma ,v_\gamma )+(Tu_\zeta ,v_\zeta) \text{ for }u,v\in
D(\wA),\tag1.10
$$
 hence if $A_\gamma $ has positive lower bound, $\operatorname{Re}(A u,u)\ge 0$ on  $ D(\wA)$ if and only if
$\operatorname{Re}(Tz,z)\ge 0$ on $ D(T)$.
%\endproclaim

Further details and many more results are found in the listed works and
the subsequent literature. There is an overview in \cite{G12},
and \cite{BGW08} connects the theory to other extension theories. We
refer to the extensive bibliographies in these works.

In the case (1.2)--(1.3), the boundary trace operator $\gamma _0$ maps $Z(A_1)$ bijectively to
$H^{-\frac12}(\partial\Omega )$ by Lions and Magenes \cite{LM68},
%($\gamma _0u=u|_{\partial\Omega }$),
and the operator $T\colon V\to W$ can be turned into an operator $L\colon
X\to Y^*$, where $X=\gamma _0V$ and $Y=\gamma _0W$ are closed
subspaces of $H^{-\frac12}(\partial\Omega )$. Using also auxiliary Neumann
boundary operators, the condition $(Au)_W=Tu_\zeta$ is turned
into a boundary condition, allowing properties of $\wA$ to be
characterized by properties of $L$.

\medskip

The immediate question for $(-\Delta )^a$ and other fractional-order operators, to get a similar discussion of
realizations rolling, is now how to choose the maximal, minimal and
solvable intermediate operators.

In 1 dimension, for the symmetric operator $A=(-\Delta )^a$ on an interval $I=(\alpha ,\beta
 )$ and $a\in (\frac12,1)$,
  Behrndt, Holtzmann and Mugnolo in \cite{BHM25} show that one can take 
$$
D(A_1)=H^{(a-1)(2a)}(\ol I),\quad D(A_\gamma )=H^{a(2a)}(\ol I),\quad
D(A_0)=H^{(a+1)(2a)}(\ol I),\tag1.11
$$
where the transmission spaces $H^{\mu (s)}(\ol I)$ are as defined in
\cite{G15}. Here $A_\gamma $ is the fractional Dirichlet
realization. The  domain  of $A_1$ has a convenient form since in 1
dimension, all solutions are
regular. Moreover, the codimension of  $D(A_0)$ in  $D(A_1)$ is
4, since there are 4 boundary values
$(t^{1-a}u)|_{\alpha },(t^{1-a}u)'|_{\alpha },(t^{1-a}u)|_{\beta  }$ and $(t^{1-a}u)'|_{\beta  }
$ to play around with. This allows for a relatively simple discussion
of the selfadjoint realizations.

In higher dimension, the domain of the maximal realization  is
far less regular, and there is an infinitely dimensional difference
betweeen the maximal and minimal domains.

Let $P$ be a classical pseudodifferential operator of order $2a$ ($0<a<1$)
on $\rn$,
\comment
with symbol $p$ expanded in terms $p_j$ homogeneous in $\xi $ of
degree $2a-j$, $p(x,\xi )\sim \sum_{j\in \N_0}p_j(x,\xi )$, being {\it
even}, i.e.,
$$
p_j(x,-\xi )=(-1)^jp_j(x,\xi )\text{ for }|\xi |\ge 1, \text{ all
}j\in \N_0.
$$
 Denote by $P'$ the formal adjoint (for which
$(P\varphi ,\psi )_{L_2(\rn)}=(\varphi ,P'\psi )_{L_2(\rn)}$,
all $\varphi ,\psi \in \Cal S(\rn)$); it is an operator with symbol
$p'(x,\xi )\sim \sum _{\alpha \in \N_0^n}\frac1{\alpha
!}\partial_x^\alpha D_\xi ^\alpha \ol p(x,\xi )$, likewise having the
prescribed properties.
\endcomment
 and let  $P'$ be the formal adjoint (for which
$(P\varphi ,\psi )_{L_2(\rn)}=(\varphi ,P'\psi )_{L_2(\rn)}$ for
$\varphi ,\psi \in C_0^\infty (\rn)$). Let $\Omega $ be  a smooth open
subset of $\rn$.
The maximal domain for $P$ as an
operator in $L_2(\Omega)$ consists of those $u\in L_2(\Omega)$ for which
$r^+Pe^+u$ is defined in $L_2(\Omega )$ in the sense of distributions on $\Omega$, i.e.\
for which 
$$
(r^+Pe^+u,\varphi )_{L_2(\Omega)}=(u,r^+P'\varphi )_{L_2(\Omega)},  \text{
all }\varphi \in C_0^\infty (\Omega).\tag1.12
$$
Here $r^+ $ denotes restriction from $\rn$ to $\Omega $ and $e^+$
extension by zero. 
Defining $P'_{00}$ as
the operator 
 acting like $r^+P'$ with domain $D(P'_{00})=C_0^\infty(\Omega) $, we
 see from (1.12) that $P_{\max}$ is the $L_2(\Omega )$-adjoint of
 $P'_{00}$. The closure $P'_{\min}$ of $P'_{00}$ is then the adjoint of
 $P_{\max}$. Thus we have:
$$
(P_{\max})^*=P'_{\min}=\overline {P'_{00}}, \text{ and }(P'_{\max})^*=P_{\min}=\overline {P_{00}}.\tag1.13
$$

In the symmetric case where  $P=P'$, we can take $A_1=\Pma$,
$A_0=\Pmi$, $H=L_2(\Omega )$. If there is a selfadjoint
invertible operator $P_\gamma $ lying between $\Pmi$ and $\Pma$, we
can take 
$A_\gamma =P_\gamma $ so that (1.1) holds; then Theorem 1.1 ff.\ is
applicable to the operators lying between $A_0$ and $A_1$. By (1.4),
$$
D(\Pma)=D(P_\gamma )\dotplus Z; \quad Z=\{u\in L_2(\Omega )\mid
r^+Pu\in L_2(\Omega )\}.\tag1.14
$$

As in the case of differential operators, the task is now to interpret
the results for {\it boundary value problems}. We note that it is not
more difficult, just notationally heavier, to treat the nonsymmetric
case with (1.13); this is the subject from Section 4 on.

The project can with minor efforts be carried out in the
constant-coefficient case $P=(1-\Delta )^a$ on
$\rnp$; this is the subject of Section 3.

Define the weighted Dirichlet and Neumann trace operators by
$$
\gamma _0^{a-1}u=\Gamma (a)\gamma _0(u/d^{a-1}),\quad \gamma _1^{a-1}u=\Gamma (a+1)\gamma _0\partial_n(u/d^{a-1});\tag1.15
$$
$d(x)=\operatorname{dist}(x,\partial\Omega )$.
We shall now describe some of the central facts resulting from the
analysis worked out below. Here $P$ is an even, strongly elliptic classical pseudodifferential
operator of order $2a\in (1,2)$ with uniquely solvable
Dirichlet problem.

\proclaim{Theorem 1.2} The closed operators $\wP$ with $\Pmi\subset
\wP\subset \Pma$ are characterized in terms of boundary conditions
$$
\gamma _0^{a-1} u\in D(L),\quad \inj_Y^*\nu _1 u= (L+\inj_Y^*S_{DN_1})\gamma _0^{a-1}u. \tag 1.16
$$
Here  $X$ and
$Y$ are closed subspaces of $H^{-a+\frac12}(\partial\Omega )$ and $L\colon X\to Y^*$ is a closed, densely defined operator; $\nu
_1=s_0\gamma _1^{a-1}$ with $s_0(x')=p_0(x',0,1)$ in local coordinates for
$x'\in\partial\Omega $, and $S_{DN_1}$ is the Dirichlet-to-Neumann
operator mapping $\gamma _0^{a-1}z$ to $\nu _1z$ when $Pz=0$ on $\Omega $.
\endproclaim

In particular, Neumann-type boundary conditions 
$$
\nu _1 u= (L+S_{DN_1})\gamma _0^{a-1}u \tag1.17 
$$
occur when $X=Y=H^{-a+\frac12}(\partial\Omega )$, with the case where
$C=L+S_{DN_1}$ is a first-order pseudodifferential operator on $\partial\Omega $
being of special interest.

\proclaim{Theorem 1.3} Assume in addition that $P$ is symmetric. Then
$\wP$ is lower bounded if and only if $X\subset Y$ and $L$ is lower bounded.
\endproclaim

\proclaim{Theorem 1.4} Assumptions as in Theorem {\rm 1.2}. When
$\lambda \in \varrho (\wP)$,  $\wP-\lambda $ corresponds to $L^\lambda
\colon D(L)\subset X\to Y^*$ in a similar way, and
there is
a Kre\u\i{}n resolvent formula
$$
(\wP-\lambda )^{-1}=(P_\gamma -\lambda )^{-1}+K^\lambda _{\gamma ,X}(L^{\lambda
})^{-1}(K^{\prime\bar\lambda }_{\gamma ,Y})^*,\tag1.18
$$
with operators $K^\lambda _{\gamma ,X}$ and $K^{\prime\bar\lambda
}_{\gamma ,Y}$ in the style of Poisson operators.
\endproclaim

Theorem 1.2, 1.3 and 1.4 are proved in Theorem 5.3, Theorem 5.13 and
Theorem 6.6, respectively.

\smallskip

\noindent {\it Outline.} Section 2 collects some notational prerequisites from
earlier papers. In Section 3, the constant-coefficient model problem
for $(1-\Delta )^a$ on $\rnp$ is treated (based on Fourier
transformation). Section 4 sets up the general theory for fractional-order
pseudodifferential operators $P$ on domains $\Omega $, relying on
\cite{G18} and in particular
analysing the relation between the nullspaces of the maximal operator and
function spaces over $\partial\Omega $. In Section 5, the
abstract results known from \cite{G68,G74} are brought forward and applied
to the current operators $P$; explicit conclusions are drawn for
Neumann-type boundary conditions. Section 6 treats problems with a
spectral parameter, describing the resolvents $(\wP-\lambda )^{-1}$
and associated operators.

\subhead 2. Preliminaries \endsubhead

The setting is the same as in other recent works of the author, in particular
\cite{G18}. Operators are considered acting on functions or distributions on
${\Bbb R}^n$, and on subsets  
 $\rnpm=\{x\in
{\Bbb R}^n\mid x_n\gtrless 0\}$ (where $(x_1,\dots, x_{n-1})=x'$), and
 bounded $C^\infty $-subsets $\Omega $ with  boundary $\partial\Omega $, and
their complements.
Restriction from $\R^n$ to $\rnpm$ (or from
${\Bbb R}^n$ to $\Omega $ resp.\ $\complement\comega$) is denoted $r^\pm$,
 extension by zero from $\rnpm$ to $\R^n$ (or from $\Omega $ resp.\
 $\complement\comega$ to ${\Bbb R}^n$) is denoted $e^\pm$. Restriction
 from $\crnp$ or $\comega$ to $\partial\rnp$ resp.\ $\partial\Omega $
 is denoted $\gamma _0$. $\Cal S(\crnp)$ stands for $r^+\Cal S({\Bbb
 R}^n)$, where $\Cal S({\Bbb R}^n)$ is Schwartz' space of rapidly
 decreasing $C^\infty $-functions (with dual space $\Cal S'({\Bbb
 R}^n)$, the temperate distributions).

We denote by $d(x)$ a function of the form $
d(x)=\operatorname{dist}(x,\partial\Omega )$ for $x\in\Omega $, $x$ near $\partial\Omega $,
extended to a smooth positive function on $\Omega $; $d(x)=x_n$ in the
case of $\rnp$. The function $\ang\xi $ stands for $(1+|\xi |^2)^\frac12 $.

A {\it pseudodifferential operator} %($\psi $do)
$P$ on ${\Bbb R}^n$ is
defined from a symbol $p(x,\xi )$ on ${\Bbb R}^n\times{\Bbb R}^n$ by 
$$
Pu=%p(x,D)u=
\operatorname{OP}(p(x,\xi ))u 
=(2\pi )^{-n}\int e^{ix\cdot\xi
}p(x,\xi )\hat u\, d\xi =\Cal F^{-1}_{\xi \to x}(p(x,\xi )\hat u(\xi
));\tag 2.1
$$  
here $\Cal F$ is the Fourier transform $(\F u)(\xi )=\hat u(\xi
)=\int_{{\Bbb R}^n}e^{-ix\cdot \xi }u(x)\, dx$. 
We refer to
textbooks such as H\"ormander \cite{H85}, Taylor \cite{T91}, Grubb \cite{G09} for the rules of
calculus. \cite{G09} moreover gives an account of the Boutet de Monvel
calculus of {\it pseudodifferential boundary problems} initiated in \cite{B71}, cf.\ also e.g.\
\cite{G96}.

We take $p$ in a symbol space $S^m_{1,0}({\Bbb R}^n\times{\Bbb R}^n)$, consisting of
$C^\infty $-functions $p(x,\xi )$
such that $\partial_x^\beta \partial_\xi ^\alpha p(x,\xi
)$ is $O(\ang\xi ^{m-|\alpha |})$ for all $\alpha ,\beta $, for some
$m\in{\Bbb R}$ (global estimates); then $p$ and $P$ have order $m$.
A symbol $p$ is said to be {\it classical} when it moreover 
has an asymptotic expansion $p(x,\xi )\sim \sum_{j\in{\Bbb
N}_0}p_j(x,\xi )$ with $p_j$ homogeneous in $\xi $ of degree $m-j$ for
$|\xi |\ge 1$, all $j$, and $p(x,\xi )- \sum_{j<J}p_j(x,\xi )\in S^{m-J}_{1,0}({\Bbb
R}^n\times \R^n)$ for all $J$.

The Sobolev spaces are defined for $s\in{\Bbb R}$ by
$$
\aligned
H^s(\R^n)&=\{u\in \SD'({\Bbb R}^n)\mid \F^{-1}(\ang{\xi }^s\hat u)\in
L_2(\R^n)\},\\
\dot H^{s}(\comega)&=\{u\in H^{s} ({\Bbb R}^n)\mid \supp u\subset
\comega \},\text{ the {\it supported} space}\\
\ol H^{s} (\Omega)&=\{u\in \D'(\Omega )\mid u=r^+U \text{ for some }U\in
H^{s} (\R^n)\},\text{ the {\it restricted} space};
\endaligned \tag2.2
$$
here $\operatorname{supp}u$ denotes the support of $u$. The definition
is also used with $\Omega =\rnp$. In much of the literature, $\ol
H^s (\Omega )$ is denoted $H^s (\Omega )$ without the overline (that
was introduced along with the notation $\dot H$ in \cite{H66, H85}), but we keep it here since it is
practical in indications of dualities, and makes the notation more
clear in formulas where
both types occur. We recall that $\ol H^s(\Omega )$ and $\dot H^{-s}(\comega)$ are dual
spaces with respect to a sesquilinear duality extending the
$L_2(\Omega )$-scalar product.

A special role in the theory is played by the {\it order-reducing
operators}. There is a simple definition of operators $\Xi _\pm^t $ on
${\Bbb R}^n$, $t\in{\Bbb R}$,
$$ 
\Xi _\pm^t =\operatorname{OP}(\chi _\pm^t),\quad \chi _\pm^t=(\ang{\xi '}\pm i\xi _n)^t ;\tag 2.3 
$$
 they preserve support
in $\crnpm$, respectively. The functions
$(\ang{\xi '}\pm i\xi _n)^t $ do not satisfy all the estimates
required for the class $S^{t }_{1,0}({\Bbb
R}^n\times{\Bbb R}^n)$, but the operators are useful for many
purposes. There is a more refined choice $\Lambda _\pm^t $
\cite{G90, G15}, with
symbols $\lambda _\pm^t (\xi )$ that do
satisfy all the estimates for $S^{ t }_{1,0}({\Bbb
R}^n\times{\Bbb R}^n)$; here $\overline{\lambda _+^t }=\lambda _-^{t }$.
The symbols have holomorphic extensions in $\xi _n$ to the complex
halfspaces ${\Bbb C}_{\mp}=\{z\in{\Bbb C}\mid
\operatorname{Im}z\lessgtr 0\}$, and hence the operators preserve
support in $\crnpm$, respectively; operators with that property are
called "plus" resp.\ "minus" operators. There is also a pseudodifferential definition $\Lambda
_\pm^{(t )}$ adapted to the situation of a smooth domain $\Omega
$, cf.\ \cite{G15}.

It is elementary to see by the definition of the spaces $H^s (\R^n)$
in terms of Fourier transformation, that the operators define homeomorphisms 
for all $s$:
$$
\Xi^t _\pm\colon H^s (\R^n) \simto H^{s- t
} (\R^n), \quad  
\Lambda ^t _\pm\colon H^s (\R^n) \simto H^{s- t
} (\R^n)\tag 2.4
$$
(and so does of course $\Xi ^t =\Op(\ang \xi ^t )=\ang D^t$). The special
interest is that the "plus"/"minus" operators also 
 define
homeomorphisms related to $\crnp$ and $\comega$, for all $s\in{\Bbb R}$: 
$$
\aligned
\Xi ^{t }_+\colon \dot H^s (\crnp )\simto
\dot H^{s- t } (\crnp),&\quad
r^+\Xi ^{t }_{-}e^+\colon \ol H^s (\rnp )\simto
\ol H^{s- t } (\rnp );
\\
\Lambda ^t_+\colon \dot H^s (\crnp )\simto
\dot H^{s- t } (\crnp),&\quad
r^+\Lambda ^t_-e^+\colon \ol H^s (\rnp )\simto
\ol H^{s- t } (\rnp );
\\
\Lambda^{(t )}_+\colon \dot H^s (\comega )\simto
\dot H^{s- t } (\comega ),&\quad
r^+\Lambda ^{(t )}_{-}e^+\colon \ol H^s (\Omega )\simto
\ol H^{s- t } (\Omega );
\endaligned \tag 2.5
$$
 here 
$r^+\Xi ^t _-e^+$  , $r^+\Lambda  ^t _-e^+$  
resp.\  $r^+\Lambda ^{(t )}_{-}e^+$ are suitably extended to large negative $s$ (cf.\ Rem.\ 1.1
 and Th.\ 1.3 in \cite{G15}). 
%The first line in (2.5) also holds with
% $\Xi $ replaced by $\Lambda $.

One has moreover that
 the operators $\Xi ^t _{+}$ and $r^+\Xi ^{t }_{-}e^+$ identify with each other's adjoints
over $\crnp$, because of the support preserving properties; more precisely,
$$%\aligned
\Xi ^{t }_{+ }\colon \dot H^{ t -s}(\crnp)\to \dot
 H^{-s}(\crnp)  \text{ and }r^+\Xi ^{t }_{-}e^+\colon \ol H ^s(\rnp)\to
\ol H ^{s- t }(\rnp)\text{ are adjoints},
%\endaligned
\tag 2.6
$$
for  all $s\in{\Bbb R}$. The same holds
for the operators $\Lambda _+^t ,r^+\Lambda ^{t }_{-}e^+$, and there is a
similar statement for $\Lambda ^{(t )}_+$ and $r^+\Lambda ^{(
t )}_{-}e^+$ relative to the set $\Omega $.

Based on the Sobolev spaces and the order-reducing operators one also
defines some special function spaces, the
%Now we rapidly recall the features of some special spaces studied
%in \cite{G15}; a more detailed account of some particular instances is
%given below in Section 3. They are the
{\it $\mu $-transmission spaces}. They were 
introduced by
H\"ormander in \cite{H66}, and further analysed and generalised to
$L_p$-spaces in \cite{G15}; they play a role as solution spaces for
 boundary value problems for fractional-order pseudodifferential
 operators.
 Let $\mu >-1$, then 
$$
\aligned
H^{\mu (s)}(\crnp)&=\Xi _+^{-\mu }e^+\ol H^{s- \mu
}(\rnp)=\Lambda  _+^{-\mu }e^+\ol H ^{s- \mu
}(\rnp)
,\quad  s> \mu -\tfrac12,\\
H^{\mu (s)} (\comega)&=\Lambda  _+^{(-\mu )}e^+\ol H ^{s- \mu
}(\Omega ),\quad  s> \mu -\tfrac12.
\endaligned\tag 2.7
$$
We shall use the spaces for $\mu =a$ and for $\mu =a-1$, with $0<a<1$.

 The following trace operators $\gamma _k^\mu $ are defined on
 $H ^{\mu (s)}(\comega)$ for $s>\mu +k+\frac12$:
$$
\gamma _k^\mu u=c_k\gamma _k(u/d^{\mu }), \quad c_k=\Gamma (\mu +1+k),
\tag 2.8
$$
where the $\gamma _k$ are the standard trace operators  $\gamma
_ku=(\partial_n^ku)|_{\partial\Omega }$, $k=0,1,\dots$. They map
 surjectively
$$
\gamma  ^\mu _k\colon H^{\mu (s)}(\comega)\to H^{s-\mu -k
-\frac12}(\partial\Omega ),\quad s>\mu +k+\tfrac12.\tag2.9
$$

 One has that $H^{\mu
 (s)} (\comega)\supset \dot H ^s(\comega)$, and the elements are
 locally in $H^s $   on $\Omega $, but at the boundary they in general have a
 singular behavior (cf.\ \cite{G15} Th.\ 5.4):
$$
H ^{\mu (s)}(\comega)\cases =\dot H ^s(\comega) \text{ if }s\in
(\mu -\tfrac12,\mu +\tfrac12),\\
\subset e^+d^\mu  \ol H ^{s- \mu }(\Omega)+\dot
H ^{s}(\comega)\text{ if }s>\mu +\tfrac12, \; s-\mu -\tfrac12\notin {\Bbb N}.
\endcases
\tag 2.10
$$
The inclusion in the second line is not an identity; here a subspace of
$e^+d^\mu  \ol H ^{s- \mu }(\Omega)$ enters nontrivially. A detailed
analysis is given e.g.\ in \cite{G19}.

For $\mu =a\in (0,1)$, $s\ge a+\frac12$, we can supplement (2.10) with
$$
H ^{a(s)}(\comega)\subset \dot H ^{a+\frac12-\varepsilon
}(\comega)\text{ for }s\ge a+\tfrac12,\text{ any }\varepsilon >0.\tag2.11
$$

\subhead 3. The model case \endsubhead

%\subsubhead 3.1 The operators connected with $(1-\Delta )^a$ on $\rnp$ \endsubs%ubhead

To introduce the theory in a relatively elementary way that just
builds on Fourier transformation (not the more advanced
composition rules for $x$-dependent pseudodifferential operators), we
begin with a demonstration of how the problems look in the  model case $P=(1-\Delta )^a$ on
$\rnp$.  This operator was 
considered in detail in \cite{G14, Appendix}, which we can build on
here. (The reader can skip this section and go directly to the general case in
Section 4.)

%We just use the $L_2$-case.
The homogeneous Dirichlet problem is the problem
$$
r^+(1-\Delta )^au=f\text{ on }\rnp,\quad \supp u \subset  \crnp.\tag3.1
$$
The operator acts as the product of $r^+\Xi ^a_{-}e^+$ and $r^+\Xi ^a_{+}$:
$$
r^+(1-\Delta )^au=(r^+\Xi ^a_{-}e^+)r^+\Xi ^a_{+}u\text{ for }u\in \dot H^a(\crnp),\tag3.2
$$
mapping onto $\ol H^{-a}(\rnp)$, with the inverse
$$
\Xi ^{-a}_{+}e^+(r^+\Xi ^{-a}_{-}e^+)\colon \ol H^{-a}(\rnp)\simto \dot
H^a(\crnp).\tag3.3
$$
The solution operator  $R_D^{a-1}$ for (3.1) with $f\in L_2(\rnp)$ is
the restriction of the inverse (3.3)  to $L_2(\rnp)$,
%is the solution operator for the homogeneous
% Dirichlet problem,
$$
R_D^{a-1} =\Xi _+^{-a}e^+(r^+\Xi _-^{-a}e^+)\colon L_2(\rnp)\simto H^{a(2a)}(\crnp),\tag3.4
$$
where $H^{a(2a)}(\crnp)\equiv \Xi _+^{-a}e^+\ol H^a(\rnp)$.
(This shows how $H^{a(2a)}(\crnp)$ comes into the
picture. A more elaborate explanation is given in the lecture note \cite{G25}.)

For the inhomogeneous Dirichlet problem
$$
r^+(1-\Delta )^au=f\text{ on }\rnp,\quad \gamma _0^{a-1}u =\varphi
\text{ on }\rnen,\quad \supp u \subset  \crnp,\tag3.5
$$
the Dirichlet trace
operator $\gamma _0^{a-1}$ is defined by
$$
\gamma _0^{a-1}u=\Gamma (a)\gamma _0(u/x_n^{a-1}).\tag3.6
$$
%here $\gamma _jv=(\partial^j_nv)|_{x_n=0}$.

Recall that
$$
 H^{(a-1)(2a+t)}(\crnp)=\Xi _+^{1-a}e^+ \ol H^{a+t+1}(\rnp),\text{ for
 }t>-a-\tfrac32.
$$
From \cite{G14, Th.\ A.1,(A-4),(A-5)}, we have

\proclaim{Theorem 3.1} Let $P=(1-\Delta )^a$, $a\in (0,1)$. For $t>-a-\frac12$,
$$
\pmatrix r^+P\\ \quad\\ \gamma _0^{a-1}\endpmatrix\colon H^{(a-1)(2a+t)}(\crnp)\to
\matrix \ol H^{t}(\rnp) \\ \times \\ H^{a+t+\frac12}({\Bbb
R}^{n-1}) \endmatrix %\quad  t>-a-\tfrac12,
\tag3.7
$$
is a homeomorphism, with inverse
$$
\pmatrix r^+P\\ \gamma _0^{a-1}\endpmatrix^{-1}=\pmatrix R^{a-1}_D & K_0^{a-1}\endpmatrix.\tag3.8
$$
The solution operator $R_D^{a-1}$   for the homogeneous
 Dirichlet problem is described in {\rm (3.4)}.
  $K_0^{a-1}$ is the Poisson-type operator with symbol
 $k_0^{a-1}(\xi )=(\ang{\xi '}+i\xi _n)^{-a}$, so 
$$
K_0^{a-1}=\Xi _+^{1-a}K_0=\tfrac1{\Gamma (a)}x_n^{a-1}K_0,\tag3.9
$$
where $K_0$ is the standard Poisson operator with symbol
$k_0=(\ang{\xi '}+i\xi _n)^{-1}$ solving the  problem  $(1-\Delta
)u=0$ on $\rnp$, $\gamma _0u=\varphi $ on $\rnen$.
\endproclaim

Clearly, 
$$
\gamma _0^{a-1}K_0^{a-1}=I,\tag3.10
$$
as implied by (3.8). There is the calculation
$$
\gamma _0^{a-1}K_0^{a-1}\varphi =\Gamma (a)\gamma _0(x_n^{1-a}(\Gamma
(a)^{-1}x_n^{a-1}K_0\varphi ))=\gamma _0K_0\varphi =\varphi ,
$$
where $\gamma _0K_0=I$ stems from the knowledge of $1-\Delta $, and
the formula 
$$
{\Cal F}_{x_n\to \xi _n }(1_{\rp}x_n^\mu e^{-\ang{\xi '} x_n})=\frac{\Gamma
  (\mu +1)}{(\ang{\xi '}
  +i\xi _n )^{\mu +1}},\quad \mu >-1,\tag3.11
$$
is used.
Note also that
$$
r^+PK_0^{a-1}=0;\tag3.12
$$
i.e., $K_0^{a-1}$ ranges in a nullspace of $r^+P$.
It is well-known that $K_0$ makes sense as a bounded operator from $H^s(\R^{n-1})$ to $e^+\ol H^{s+\frac12}(\rnp)$
for all $s\in\R$; hence (cf.\ (3.10))  the definition of $K_0^{a-1}$  extends
to Sobolev spaces of negative orders, 
$$
K_0^{a-1}\colon H^{a+t+\frac12}(\R^{n-1})\to \{u\in H^{(a-1)(2a+t)}(\crnp)\mid r^+Pu=0\},\tag3.13
$$
as long as the transmission space is well-defined, that is for
$t>-a-\frac32$.

Moreover, because of the
simple relation between $K_0^{a-1}$ and $K_0$ in (3.9), we have a
simple relation between the nullspaces of $(1-\Delta )^a$ and $1-\Delta $:

\proclaim{Theorem 3.2} Let $t>-a-\frac32$.
A distribution  $u\in H^{(a-1)(2a+t)}(\crnp) $ satisfies
$$
\cases
r^+(1-\Delta )^au&=0 \text{ in }\rnp,\\
\gamma _0(u/x_n^{a-1})&=\varphi \text{ on }{\Bbb R}^{n-1},\\
\supp u&\subset \crnp,
\endcases
\tag3.14
$$
if and only if $v=u/x_n^a$ satisfies
$$
\cases
r^+(1-\Delta )v&=0 \text{ in }\rnp,\\
\gamma _0v&=\varphi \text{ on }{\Bbb R}^{n-1},\\
\supp v&\subset \crnp;
\endcases
\tag3.15
$$
here $\varphi \in H^{a+t+\frac12}(\R^{n-1})$,   $v\in e^+\ol H^{a+t+1}(\rnp)$.
\endproclaim

\demo{Proof}
In view of (3.8)--(3.9), (3.12) and the fact that $K_0^{a-1}=\tfrac1{\Gamma
(a)}x_n^{a-1}K_0$, the statement is obvious for $t>-a-\frac12$.

To include lower values of $t$, we recall some information on $1-\Delta $.
For this operator it is an old well-known fact that
$$
\pmatrix 1-\Delta \\ \quad \\\gamma _0\endpmatrix\colon \ol H^{2+t}(\crnp)\to
\matrix \ol H^{t}(\rnp) \\ \times \\H^{t+\frac32}({\Bbb
R}^{n-1}) \endmatrix
\tag3.16
$$
is a homeomorphism for $t>-\frac32$, with inverse
$$
\pmatrix 1-\Delta \\ \gamma _0\endpmatrix^{-1}=\pmatrix R_D & K_0\endpmatrix;\tag3.17
$$
in particular, $K_0$ maps $Z^s_{1-\Delta }=\{u\in \ol H^s(\rnp)\mid (1-\Delta
)u=0\}$ bijectively to $H^{s-\frac12}({\Bbb R}^{n-1})$ for $s>\frac12$,
with inverse $\gamma _0$. It
is accounted for in \cite{G68, Prop.\ III.1.1, Th.\ I.3.2} how this
mapping property of $K_0$ extends to all $s\in\R$ by application of results in
Lions and Magenes \cite{LM68}:
$$
K_0\colon H^{s-\frac12}({\Bbb
R}^{n-1})\overset\sim\to\rightarrow  Z^s_{1-\Delta }\text{ for }s\in\R,\text{ with inverse }\gamma _0.\tag 3.18
$$

For $t\in (-a-\frac32,-a-\frac12)$, $H^{(a-1)(2a+t)}(\crnp)$ equals $\Xi
_+^{1-a}e^+\ol H^{a+1+t}(\rnp)=\dot H^{2a+t}(\crnp)$, since $a+1+t\in
(-\frac12, \frac12)$. For $r\in (-\frac12,\frac12)$, the operator $K^{a-1}_0=\Xi _+^{1-a}K_0$ maps continuously
$$
K_0^{a-1}\colon  H^{r-\frac12}({\Bbb R}^{n-1})\to \Xi _+^{1-a}\dot H^r(\crnp)=\dot H^{r+a-1}(\crnp)
$$
hence with $r=t+a+1$,
$$
K_0^{a-1}\colon  H^{t+a+\frac12}({\Bbb R}^{n-1})\to \dot
H^{2a+t}(\crnp)=H^{(a-1)(2a+t)}(\crnp)\text{ for }t\in (-a-\tfrac32,-a-\tfrac12)
$$
with left inverse $\gamma _0^{a-1}$. By \cite{G15, Th.\ 4.2}, $r^+P$
maps continuously $H^{(a-1)(2a+t)}(\crnp)$ into $\ol H^t(\rnp)$ for
$t>-a-\tfrac32$; then 
the identity (3.9) extends by continuity to be valid also for $t\in
(-a-\tfrac32,-a-\tfrac12) $. The value $t=-a-\frac12$ is included by
interpolation.
\qed\enddemo

Another aspect of this result is the following:

\proclaim{Corollary 3.3} Let $P=(1-\Delta )^a$. For $s>a-\frac32$, define
$$
Z^s_P=\{u\in H^{(a-1)(s)}(\crnp)\mid r^+Pu=0\},\tag3.19
$$
then  $\gamma _0^{a-1}$ maps $Z^s_P$ homeomorphically onto
$H^{s-a+\frac12}(\R^{n-1})$ with inverse $K_0^{a-1}$.
\endproclaim

\demo{Proof} It is seen from the proof of Theorem 3.1 that
 (3.18) carries over to the fractional situation:
$$
K^{a-1}_0\colon H^{t+a+\frac12}({\Bbb
R}^{n-1})\overset\sim\to\rightarrow  Z^{2a+t}_{P }\text{ for
}t>-a-\tfrac32
,\tag 3.20
$$
with inverse $\gamma _0^{a-1}$. Take $s=2a+t$.\qed
\enddemo

We observe in particular:

\proclaim{Corollary 3.4} Let $P=(1-\Delta )^a$. If $a\in (\frac12,1)$,
then $Z^0_P=\{u\in L_2(\rnp)\mid r^+Pu=0\} $, and $K_0^{a-1}$ defines a homeomorphism
$$
K_0^{a-1}\colon H^{-a+\frac12}(\R^{n-1})\overset\sim\to\rightarrow   Z^0_P=
\{u\in L_2(\rnp)\mid r^+Pu=0\}.\tag3.21
$$

\endproclaim

\demo{Proof}
When $a\in (\frac12,1)$, $1-a\in (0,\frac12)$, so
$$
H^{(a-1)(0)}(\crnp)=\Xi _+^{1-a}e^+\ol H^{1-a}(\rnp)=\Xi
_+^{1-a}\dot H^{1-a}(\crnp)=L_2(\rnp).\tag3.22
$$
Then 
$$
 Z^0_P=\{u\in H^{(a-1)(0)}(\crnp)\mid
r^+Pu=0\}
=
\{u\in L_2(\rnp)\mid r^+Pu=0\} ,
\tag3.23
$$
and the result follows as a special case of Corollary 3.3. \qed
\enddemo

Consider the maximal and mimimal operators associated with
$P=(1-\Delta )^a$, cf.\ Section 1. 
As an intermediate operator between $\Pma$ and $\Pmi$, we take the
Dirichlet realization  $P_\gamma $, with domain
$$
D(P_\gamma )=H^{a(2a)}(\crnp)=\{u\in H^{(a-1)(2a)}(\crnp)\mid \gamma _0^{a-1}u=0\};\tag3.24
$$
recall that
$P_\gamma $ is bijective from
$H^{a(2a)}(\crnp)$ to $L_2(\rnp)$ with  inverse $R_D^{a-1}$, cf.\
(3.4).
Since $L_2(\rnp )\supset
H^{a(2a)}(\crnp)\supset C_0^\infty (\rnp)$, 
$$
P_{\max}\supset P_\gamma  \supset P_{\min}.\tag3.25
$$

For $a\in (\frac12,1)$,  we can now give a closer description of the operators
$P_{\max}$ and $P_{\min}$.

\proclaim{Theorem 3.5} Let $a\in (\frac12,1)$. The maximal and minimal operators for
$P=(1-\Delta )^a$ on $\rnp$ satisfy:
$$
\aligned
D(P_{\max})& = H^{a(2a)}(\crnp)\dotplus Z^0_P,\\
D(P_{\min})&=\dot H^{2a}(\crnp).
\endaligned
\tag3.26
$$
Moreover, $H^{(a-1)(2a)}(\crnp)\subset
D(\Pma)$.
\endproclaim

\demo{Proof}
We know from (1.14) that $D(\Pma)=D(P_\gamma )\dotplus Z$, where
 $D(P_\gamma )=H^{a(2a)}(\comega)$ by (3.       4) and $Z=\{u\in L_2(\Omega )\mid
r^+Pu\in L_2(\Omega )\}$. By Corollary 3.4, $Z=Z^0_P$ when $a>\frac12$.

Concerning $D(P_{\min})$, we observe:
 $P_{\min}\subset P_\gamma
$ as a closed operator in $L_2(\rnp)$, and for $P_\gamma $, the graph-norm equals the
$H^{a(2a)}(\crnp)$-norm. Let $u_n\in C_0^\infty (\rnp)$ converge to
$u$ in  $H^{a(2a)}(\crnp)$, then when
$$
u_n\to u \text{ in }H^{a(2a)}(\crnp)=\Xi _+^{-a} e^+\ol H^a(\rnp),
$$
$v_n=r^+\Xi _+^{a}u_n$ converges in $\ol H^a(\rnp)$ to a function $v\in \ol
H^a(\rnp)$. Here since $u_n\in \bigcap_{s\ge0} \dot H^s(\crnp)$ for
all $n$, $v_n\in \bigcap_{s\ge0} \dot H^s(\crnp)$ for
all $n$, so
the limit
function $v$ is in the closed subset $\dot H^a(\crnp)$ of $\ol
H^a(\rnp)$.
Thus
$u\in \Xi _+^{-a}\dot H^a(\crnp)= \dot H^{2a}(\crnp)$; the convergence
takes place there. Hence $D(P_{\min})\subset\dot H^{2a}(\crnp)$, and since
 $C_0^\infty (\rnp)$ is dense in the space,
 $
D(P_{\min})=\dot H^{2a}(\crnp).$

For the last observation, note that when $a>\frac12$, then
$H^{(a-1)(2a)}(\crnp)\subset H^{(a-1)(0)}(\crnp)=
L_2(\rnp )$;
then since $r^+Pu\in L_2(\rnp )$ for $u\in H^{(a-1)(2a)}(\crnp)$,
the latter space is contained in
$D(\Pma)$.\qed

\enddemo

There is also a Neumann boundary operator 
$$
\gamma _1^{a-1}\colon u\mapsto \Gamma (a+1)\gamma
_0(\partial_nu/x_n^{1-a}), \tag3.27
$$
going from $H^{(a-1)(s)}(\crnp)$ to $H^{s-a-\frac12}(\R^{n-1})$ for
$s>a+\frac12$; it defines a solvable Neumann problem (cf.\ \cite{G14,
Th.\ A.2}):

\proclaim{Theorem 3.6} With $P=(1-\Delta )^a$, $a\in (0,1)$, there
holds for  $t>-a+\frac12$;
%there states that the
%operator in (A.5)
$$
\pmatrix r^+P\\ \quad\\ \gamma _1^{a-1}\endpmatrix\colon H^{(a-1)(2a+t)}(\crnp)\to
\matrix \ol H^{t}(\rnp) \\ \times \\ H^{a+t-\frac12}({\Bbb
R}^{n-1}) \endmatrix %\quad  t>-a+\tfrac12,
\tag3.28
$$
is a homeomorphism, with inverse
$$
\pmatrix r^+P\\ \gamma _1^{a-1}\endpmatrix^{-1}=\pmatrix R^{a-1}_N & K_N^{a-1}\endpmatrix.\tag3.29
$$
Here
$$
\aligned
K_N^{a-1}&=-a^{-1}K_0^{a-1}\ang{D'}^{-1}=-a^{-1}\Xi
_+^{1-a}K_0\ang{D'}^{-1},\\
R_N^{a-1}&=(1-K_N^{a-1}\gamma _1^{a-1})R_D^{a-1}.
\endaligned \tag3.30
$$

\endproclaim

In this theorem, the Neumann boundary operator is defined on $Z^{t+2a}_P$ for
$t>-a+\tfrac12$. %, and it extends to values $t>a-\frac12$ by (3.17).
We can extend it  further down:

Note that
$$
K_N^{a-1}=-K_D^{a-1}(a\ang{D'})^{-1},\tag3.31
$$
hence the functions  $z\in Z^{t+2a}_P$ satisfy
$$
\gamma _1^{a-1}z=-a\ang{D'}\gamma _0^{a-1}z. \tag3.32
$$
Thus the elementary pseudodifferential operator  $-a\ang{D'}$ is the
Dirichlet-to-Neumann operator $S_{DN}$ for $P$ in
this setup;
$$
S_{DN}=-a\ang{D'}.\tag3.33
$$
The equation (3.32) can now be used to define $\gamma _1^{a-1}$ in
a consistent way on spaces
$Z_P^{t+2a}$  when $\gamma _0^{a-1}$ is defined, namely for $t$ down
to $t>-a-\frac32$. Thereby (with $s=t+2a$)
$$
\gamma _1^{a-1}\colon Z^s_P\to H^{s-a-\frac12}(\rnen)\text{ for }s>a-\tfrac32.\tag3.34
$$

%When $a>\frac12$,
In particular,
$Z^0_P$ is included, which allows us to follow Corollary 3.4 up with: 

\proclaim{Corollary 3.7} If $a\in (\frac12,1)$, then $Z^0_P=\{u\in
L_2(\rnp)\mid r^+Pu=0\} $, and $\gamma _1^{a-1}$ is well-defined from $Z^0_P$
to $H^{-a-\frac12}(\R^{n-1})$ with inverse $K_N^{a-1}$.

\endproclaim

%\subsubhead 3.2 Extension theory for boundary problems in the model case \endsu%bsubhead

From now on we write $Pu$ for $\Pma u$ (and $P_\gamma u,\wP u$ etc.),
tacitly understanding the indication of $r^+$ in front of $P$.

As shown in \cite{G18, Th.\ 3.3}, $P$ has a Green's formula (for  $u,v\in
H^{(a-1)(2a)}(\crnp)$, say)
$$( Pu,v)_{\rnp }-(u, Pv)_{\rnp }=(\gamma ^{a-1} _1u,\gamma ^{a-1}_0v)_{\R^{n-1}}
-(\gamma ^{a-1}_0u, \gamma _1^{a-1}v)_{\R^{n-1} }.\tag3.35$$
By \cite{G18, Lemma 3.2} there also holds a formula
$$
\aligned
\ang{ Pu,V_0}_{\ol H^{\frac12-a+\varepsilon }(\rnp), \dot
H^{a-\frac12-\varepsilon }(\crnp)}&=\ang{ Pu_\gamma ,V_0}_{\ol H^{\frac12-a+\varepsilon }(\rnp), \dot
H^{a-\frac12-\varepsilon }(\crnp)}\\
&=
( \gamma _1^{a-1}u+a\ang{D'}\gamma _0^{a-1}u,\gamma _0^{a-1}V_0)_{L_2(\rnen)},
\endaligned\tag3.36
$$
 for $u\in H^{(a-1)(2a+t)}(\crnp)$, $V_0\in Z^{2a+t}_P$ with
 $t>-a+\frac12$.

%[kan den udvides til $Z^0_P$? det g'r vi nedenfor]

Recall the definition of the {\it Dirichlet-to-Neumann} operator
$S_{DN}$ (cf.\ (3.33)):
$$
S_{DN}=\gamma _1^{a-1}K_0^{a-1}=-a\ang{D'}\colon H^s(\R^{n-1})\to
H^{s-1}(\R^{n-1}), \text{ all }s;
   \tag3.37$$
it maps the Dirichlet boundary value into the Neumann boundary value
for null-solutions.  We now define the  {\bf reduced Neumann trace
operator} on $D(\Pma)$ by
$$
\Gamma = 
 \gamma _1^{a-1}-S_{DN}\gamma _0^{a-1}.
$$

In the following, the sesquilinear duality $\ang{\varphi
,\psi }_{H^s(\R^{n-1}),H^{-s}(\R^{n-1})}$ is written for short as $\ang{\varphi
,\psi }_{s,-s}$. 

\proclaim{Theorem 3.10} Let $a\in (\frac12,1)$.
 The   reduced Neumann trace operator $\Gamma $  satisfies
%  $\Gamma $ on $D(\Pma)$ by 
$$\Gamma = \gamma _1^{a-1}-S_{DN}\gamma _0^{a-1}= \gamma _1^{a-1}P_\gamma ^{-1}\Pma
\colon D(\Pma)\to  H^{a-\frac12}(\R^{n-1} );\tag3.38$$
it is continuous and surjective, and vanishes on $Z^0_P$.
Moreover there holds the {\bf modified Green's formula}: 
$$( Pu,v)-(u, Pv)=\ang{\Gamma u,\gamma _0^{a-1}v}_{a-\frac12,-a+\frac12}-\ang{\gamma _0^{a-1}u,
\Gamma v}_{-a+\frac12,a-\frac12}, \tag3.39$$
valid for all $u,v\in D(\Pma)$. In particular,
$$( Pu,z)=\ang{\Gamma u,\gamma _0^{a-1}z}_{a-\frac12,-a+\frac12},\text{ when }u\in
D(\Pma), \; z \in Z^0_P.\tag3.40 
$$
\endproclaim

\demo{Proof} We use that $D(\Pma)=D(P_\gamma )\dotplus Z^0_P$. The first
formulation of $\Gamma u$ makes sense on
$D(\Pma)$ since it does so on $D(P_\gamma )$, and on $Z^0_P$ by
Corollaries 3.4 and 3.7. For the second formulation of $\Gamma $, note that
when $u=v+z$ with $v=P_\gamma
^{-1}\Pma u$ and $z\in Z^0_P$, 
$$
S_{DN}\gamma _0^{a-1}u= %S_{DN}\gamma _0^{a-1}w+
S_{DN}\gamma _0^{a-1}z=\gamma  _1^{a-1}z=\gamma  _1^{a-1}(u-v)= \gamma
_1^{a-1}u-\gamma  _1^{a-1}P_\gamma ^{-1}\Pma u.\tag3.41
$$
Here $P_\gamma ^{-1}\Pma$ maps $D(\Pma)$ surjectively to $H^{a(2a)}(\crnp)$, which is
mapped by $\gamma _1^{a-1}$ to $ H^{a-\frac12}(\R^{n-1} )$. The
surjectiveness of the last mapping follows from the fact that $\gamma
_1^{a-1}u=\gamma _0^au$ when $u\in H^{a(2a)}(\crnp)$ (since $\gamma
_0^{a-1}u=0$ there). Here
$H^{a(2a)}(\crnp)=\dot H^{2a}(\crnp)\dotplus
x_n^aK_0H^{a-\frac12}(\R^{n-1})$, where, in the decomposition $u=w+z$,
$\gamma _0^au=\gamma _0^az$ runs through all of
$H^{a-\frac12}(\R^{n-1})$ (cf.\ \cite{G19, Lemma 3.3}).

For the formula (3.40), we have its validity for $u\in  H^{(a-1)(2a+t)}(\crnp)$, $z\in Z^{2a+t}_P$ with
 $t>-a+\frac12$, by
(3.36) known from \cite{G18}. In view of the mapping property of
$\Gamma $ just shown and the mapping property of $\gamma _0^{a-1}$ on
$Z^0_P$ shown in Corollary 3.4, the formula extends by continuity to
$u\in D(\Pma)$, $z\in Z^0_P$. 

Finally, 
since $P_\gamma $ is
selfadjoint and $ Pu= P u_\gamma $, we have for $u,v\in D(\Pma)$:
$$
\aligned
( Pu,v)-(u, Pv)&=( Pu_\gamma ,v_\gamma +v_\zeta )-(u_\gamma
+u_\zeta , Pv_\gamma )\\
&=( Pu ,v_\zeta )-(u_\zeta , Pv )\\
&=
\ang{\Gamma u,\gamma _0^{a-1}v_\zeta }_{a-\frac12,-a+\frac12}-\ang{\gamma _0^{a-1}u_\zeta ,
\Gamma v}_{-a+\frac12,a-\frac12}\\
&=
\ang{\Gamma u,\gamma _0^{a-1}v}_{a-\frac12,-a+\frac12}-\ang{\gamma _0^{a-1}u,
\Gamma v}_{-a+\frac12,a-\frac12}
\endaligned\tag3.42
$$
using (3.40); this shows (3.39).\qed                                                                                                                                       
\enddemo

This theorem (shown in the differential operator case in \cite{G68,
Th.\ III 1.2}) is the basis for turning  the abstract characterizations
of realizations (operators in $\Cal M_c$) in Theorem 1.1 into
concrete boundary conditions. For $(1-\Delta )^a$ on $\rnp$, this goes
in exactly the same way as for $x$-dependent operators $P$ on general domains 
$\Omega \subset \rn$ in Sections 5 and 6 further below, so to spare
repetitions, we refer the remaining discussion of $(1-\Delta )^a$ to
these sections.

\subhead 4. Boundary operators and Green's formula for general
fractional operators\endsubhead

\subsubhead 4.1 The operator $P$ and associated operators\endsubsubhead

Consider now a more general $2a$-order pseudodifferential
operator $P$ on $\rn$ and its realizations defined by boundary
conditions on domains in $\rn$. Throughout the rest of the paper we
assume that $\Omega $ is a
smooth open bounded subset  of $\rn$. The operator $P$ is taken to satisfy
the same conditions as those prescribed in \cite{G18, Sect.\ 5}:

\proclaim{Assumption 4.1} $P$ is a classical pseudodifferential
operator on $\rn$ of order $2a$, $0<a<1$, such that the symbol $p(x,\xi
)$, expanded in terms $p_j$ homogeneous of order $2a-j$ in $\xi $:
$$
p(x,\xi )\sim {\sum}_{j\in\N_0}p_j(x,\xi )\text{ with }p_j(x,t\xi
)=t^{j-2a}p_j(x,\xi )\text{ for }|\xi |\ge 1
$$
satisfies:
\roster
\item $\partial_x^\beta \partial_\xi ^\alpha [p(x,\xi )- \sum_{j<J}p_j(x,\xi
)]$ is $O(\ang\xi ^{2a-|\alpha |-J})$, all $\alpha ,\beta \in\N_0$, $J\in \N_0$,
\item $p_j(x,-\xi )=(-1)^jp_j(x,\xi )$, all $j$, $|\xi |\ge 1$,
\item $|p_0(x,\xi )|\ge c_0|\xi |^{2m}$ with $c_0>0$, and $\arg
p_0(x,\xi )\neq \theta _0$ for some angle $\theta _0$, all
$x$, all $|\xi |\ge 1$.
\endroster
\endproclaim

Condition (3) is in particular satisfied when $P$ is {\it strongly
elliptic}, i.e., 
$$
\operatorname{Re}p_0(x,\xi )\ge c_0|\xi |^{2m}\text{  with }c_0>0,
\text{ for all }|\xi |\ge 1.\tag4.1
$$

The full pseudodifferential calculus includes smoothing operators. The
fractional Laplacian $(-\Delta )^a$ fits into the picture in the way
that  $(-\Delta )^a=\OP(|\xi |^{2a})=P_1+P_2$, where
$P_1=\OP((1-\psi(\xi ))|\xi |^{2a} )$ with $\psi \in C_0^\infty(|\xi |<1)$
equal to 1 for $|\xi |\le \frac12$, is as in Assumption 4.2, and
$P_2=\OP(\psi(\xi )|\xi |^{2a} )$ is smoothing,  mapping $\bigcup_{t\in\R}
H_q^t(\rn)$, hence $\Cal E'(\rn)$, to $\bigcap_{t\in\R}
H_q^t(\rn)\subset C^\infty (\rn)$ (any $q\in (1,\infty $)). Hereby, $P=(-\Delta )^a$ is
included in the regularity analysis over bounded
sets.

It is known from \cite{G15, Th.\ 4.2} that when $P$ satisfies (1) and (2) in
Assumption 4.1, then $r^+P$ is continuous
$$
r^+P\colon H^{\mu (s)}(\comega)\to \ol
H^{s-2a}(\Omega )\text{ for }s>\mu -\tfrac12,\text{ when }\mu =a \text{
or }\mu =a-1.\tag4.2
$$
Moreover, when the full Assumption 4.1 is satisfied, the
solutions of the homogeneous Dirichlet problem
$$
r^+Pu=f\text{ on }\Omega ,\quad \supp u \subset  \comega,\tag4.3
$$
satisfy by \cite{G15, Th.\ 4.4}, that
$$
f\in \ol H^{s-2a}(\Omega )\implies u\in H^{a(s)}(\comega)\text{ when
}s>a-\tfrac12;\tag4.4
$$ here it is
assumed that $u\in \dot H^\sigma (\comega)$ for some $\sigma
>a-\frac12$. In these spaces, (4.3) is Fredholm solvable (i.e., there
is existence and uniqueness of solution modulo finite dimensional subspaces).

It is also known from \cite{G15, Th.\ 6.1} that
the operator representing the inhomogeneous
Dirichlet problem
$$
r^+Pu=f\text{ on }\Omega ,\quad \gamma _0^{a-1}u=\varphi \text{ on }\partial\Omega ,\quad \supp u \subset  \comega,\tag4.5
$$
satisfies
$$
\{r^+P, \gamma _0^{a-1}\}\colon H^{(a-1) (s)}(\comega)\to \ol
H^{s-2a}(\Omega )\times H^{s-a+\frac12}(\partial\Omega )\text{ for }s>a -\tfrac12,\tag4.6
$$
defining a Fredholm operator.

The results we are aiming for require an additional hypothesis:

\proclaim{Assumption 4.2} $P$ is as in Assumption {\rm 4.1}, and
moreover, $a>\frac12$ and the Dirichlet realization  $P_\gamma $ on
$\Omega $ is bijective.
\endproclaim

The Dirichlet realization $P_\gamma $ is the operator in $H=L_2(\Omega
)$ acting as in (4.3)
for $f\in L_2(\Omega )$ (taking $u\in \dot H^a(\comega)$). By the
already mentioned results, this problem
is Fredholm solvable under Assumption 4.1, with $D(P_\gamma
)=H^{a(2a)}(\comega)$. Unique solvability holds e.g.\ when
$\operatorname{Re}\int_\Omega Pu\,\bar u\,dx>0$ for $u\in \dot
H^a(\comega )\setminus 0$. (There is more on the formulation via
sesquilinear forms in Section 5.3 below.)

A very important point when we want to set up an extension
theory for such operators $P$
is to get a satisfactory description of the $L_2$-nullspace $\{u\in L_2(\Omega )\mid r^+Pe^+u=0\}$ and its relation to boundary values.

The calculations of solution operators in \cite{G18, Ch.\ 5} are made first in the case of variable-coefficient
operators $P$ on the halfspace $\rnp$, and next carried over to
$\Omega $ by transformations using local coordinates. Most of what we need
has been done there and we build on it in the following.

Let $P$ satisfy Assumption 4.1.
It is shown in \cite{G18, Th.\ 5.2} that when $P$ on $\rn$ is factorized as 
$$
P=\Xi _-^aQ\Xi _+^a,\quad Q\sim Q^-Q^+,\tag4.7
$$
and we define the Poisson operator $K_{Q^+}$ from $\rnen$ to $\rnp$ by
$$
\aligned
K_{Q^+}\varphi &=r^+\Xi _+^{-1}\widetilde Q^+(\varphi (x')\otimes
\delta (x_n))=\operatorname{OPK}(k_{Q^+})\varphi ,\\
k_{Q^+}(x',\xi )&=(\ang{\xi '}+i\xi _n)^{-1}\#\widetilde
q^{+\prime}(x',0,\xi ),
\endaligned\tag4.8
$$
(where $\widetilde Q^+$ is a parametrix of $Q^+$,  $q^{+\prime}$ is
its symbol in $(x',y_n)$-form, and $\operatorname{OPK}$ stands for the
definition of a Poisson operator from a given symbol), then
$$
K_D=\Xi _+^{1-a}e^+K_{Q^+}\colon
H^{s-a+\frac12}(\rnen)\to H^{(a-1)(s)}(\crnp), \quad s>a-\tfrac12 ,\tag4.9
$$
defines an approximate solution of the problem
$$
r^+Pu=0\text{ on }\rnp, \quad \gamma _0^{a-1}u=\varphi \text{ at }x_n=0,\tag4.10
$$
in the sense that
$$
\gamma _0^{a-1}K_D=I,\quad r^+PK_D=\Cal S\colon
H^{s-a+\frac12}(\rnen)\to C^\infty (\crnp).\tag 4.11
$$
For our present purposes, where $a>\frac12$, we need to extend this
result to allow $s=0$. We can in fact extend it down to $s>a-\frac32$:

Since $K_{Q^+}$ is a Poisson operator 
of order 0 in the Boutet de Monvel calculus, it maps
$$
K_{Q^+}\colon
H^{s-a+\frac12}(\rnen)\to e^+\ol H^{s-a+1}(\rnp)\text{ for all }s\in \R.
$$
The composition with $\Xi _+^{1-a}$ maps this to 
$
\Xi _+^{1-a}e^+\ol H^{s-a+1}(\rnp)$, which equals
$H^{(a-1)(s)}(\crnp)$ for $s>a-\frac32$. The formulas extend by
continuity to these lower values of $s$. Thus we have the improved version of \cite{G18, Th.\ 5.2}:

\proclaim{Theorem 4.3} Let $P$ satisfy Assumption {\rm 4.1}. The operator $K_D$ defined in
{\rm (4.9)} maps 
$$
K_D=\Xi _+^{1-a}e^+K_{Q^+}\colon
H^{s-a+\frac12}(\rnen)\to H^{(a-1)(s)}(\crnp), \quad s>a-\tfrac32 ;\tag4.12
$$
it defines an approximate solution of {\rm (4.10)}
in the sense that
$$
\gamma _0^{a-1}K_D=I,\quad r^+PK_D=\Cal S\colon
H^{s-a+\frac12}(\rnen)\to C^\infty (\crnp) \text{ for }s>a-\tfrac32.\tag 4.13
$$

\endproclaim

Now consider the operators defined in relation to $\Omega $.

Corollary 5.6 in \cite{G18} deals with the case when there is unique
solvability
%of the Dirichlet problem  on a bounded smooth set $\Omega $. Here
%there is an exact solution operator;
 of 
$$
r^+Pu=0\text{ on }\Omega , \quad \gamma _0^{a-1}u=\varphi \text{ on
}\partial\Omega ,\quad \supp u\subset \comega ;\tag4.14
$$
let us denote the solution operator
$K_D^{a-1}$ for precision.
The calculations in \cite{G18} lead to the construction of an approximate
Poisson-like 
solution operator $K_{D,1}^{a-1}$ with mapping properties as in
Theorem 4.3 over $\Omega $. An analysis as in \cite{G18, Cor.\ 5.6} shows that
$K_D^{a-1}-K_{D,1}^{a-1}=R_D^{a-1}\Cal S$, where $\Cal S\colon
H^{s-a+\frac12}(\partial\Omega )\to C^\infty (\comega) \text{ for
}s>a-\tfrac32$. Hence since $R_D^{a-1}$ maps $C^\infty
(\comega)$ to $\Cal E_a(\comega)$, 
$$
K_D^{a-1}-K_{D,1}^{a-1}\colon
H^{s-a+\frac12}(\partial\Omega )\to \Cal E_a (\comega) \text{ for
}s>a-\tfrac32.\tag4.15
$$
Using the properties of $K_{D,1}^{a-1}$ and adding the operator in (4.15), we can conclude for the true solution operator:

\proclaim{Theorem 4.4} When the Dirichlet problem for $P$ is uniquely
solvable on $\Omega $, then the solution operator $K_D^{a-1}$ of {\rm
(4.14)} satisfies:
$$
K_D^{a-1}\colon
H^{s-a+\frac12}(\partial\Omega )\to H^{(a-1)(s)}(\comega) \text{ for
}s>a-\tfrac32.\tag4.16
$$

\endproclaim

The nullspace of $P$ is defined in general as 
$$
Z^s_P=\{u\in H^{(a-1)(s)}(\comega)\mid r^+Pu=0\}, \quad s>a-\tfrac32,\tag4.17
$$
and we have in view of the unique solvability of (4.14) that
$K_D^{a-1}$ defines a homeomorphism
$$
K_D^{a-1}\colon
H^{s-a+\frac12}(\partial\Omega )\simto Z^s_P \text{ with inverse
$\gamma _0^{a-1}$ for
}s>a-\tfrac32.\tag4.18
$$
Note that since $H^t(\partial\Omega )$ is dense in
$H^{t'}(\partial\Omega )$ for $t>t'$, the homeomorphism propertry
implies that
$$
Z^s_P\text{ is dense in }Z^{s'}_P\text{ for }s>s'>a-\tfrac32.\tag4.19
$$

When $a>\frac12$, 
$H^{(a-1)(s)}(\comega)=\dot H^s(\comega)$ for $s-a\in
(-\frac32,-\frac12)$; then
$$
Z^s_P=\{u\in \dot H^s(\comega)\mid r^+Pu=0\}, \quad s\in (a-\tfrac32, a-\tfrac12).\tag4.20
$$
This allows $s=0$, so we have from (4.18), (4.20):

\proclaim{Corollary 4.5} Let $P$ satisfy Assumption {\rm 4.2}.
%When $a>\frac12$ and the Dirichlet problem for $P$ is uniquely
%solvable on $\Omega $,
Then 
$$
Z^0_P=\{u\in L_2(\Omega )\mid r^+Pu=0\},
$$
and $\gamma _0^{a-1}$ defines a homeomorphism
$$
\gamma _0^{a-1}\colon Z^0_P\simto  H^{-a+\frac12}(\partial\Omega
),\text{ with inverse }K_D^{a-1}.\tag4.21
$$
\endproclaim

We now have the ingredients to characterize $D(\Pma)$ and $D(\Pma')$
in case $a>\frac12$.

\proclaim{Theorem 4.6} Let $P$ satisfy Assumption {\rm 4.2}.
%Let $a\in (\frac12,1)$. Let $P$ satisfy xxx,
%and assume that $P_\gamma \colon H^{a(2a)}(\comega)\to L_2(\Omega )$
%is bijective.
The maximal and minimal operators for
$P$ and $P'$ on $\Omega$ have the domains:
$$
\aligned
D(P_{\max)}& = H^{a(2a)}(\comega)\dotplus Z^0_P,\quad D(P'_{\max}) = H^{a(2a)}(\comega)\dotplus Z^0_{P'},\\
D(P_{\min})&=\dot H^{2a}(\comega)=D(P'_{\min}) .
\endaligned
\tag4.22
$$
Moreover, $H^{(a-1)(2a)}(\comega)$ is contained in $D(\Pma)$ and  $D(\Pma')$.
\endproclaim

\demo{Proof} In the nonsymmetric case, (1.14) holds for $P$ and the
analogous formulation holds for $P'$. The Dirichlet domains equal
$H^{a(2a)}(\comega)$ by \cite{G15, Th.\ 4.4} as noted above, and the nullspaces equal
$Z^0_P$ resp.\ $Z^0_{P'}$ by Corollary 4.5.
For the minimal domains we argue as in the proof of Theorem 3.5,
copying also the proof of the last statement. \qed
\enddemo

Note that (4.21) and (4.22) imply the continuity of
$$
\gamma _0^{a-1}\colon D(\Pma)\to  H^{-a+\frac12}(\partial\Omega
).\tag4.23
$$

With the Neumann boundary operator
$$
\gamma _1^{a-1}\colon u\mapsto \Gamma (a+1)\gamma
_0(\partial_n(u/d^{a-1})), \tag4.24
$$
we can as in \cite{G18} define the Dirichlet-to-Neumann operator under
Assumption 4.1:  
$$
S_{DN}= \gamma _1^{a-1}K_D^{a-1}.\tag4.25
$$

Now let $P$ satisfy Assumption 4.2.
%Now assume that $a>\frac12$ and that $P_\gamma $ is bijective.
The definition (4.24) at first makes sense on $H^{(a-1)(s)}(\comega)$
for $s>a+\frac12$. However, we have in view of (4.15):
$$
S_{DN}=\gamma _1^{a-1}K_D^{a-1}=
\gamma _1^{a-1}K_{D,1}^{a-1}+\gamma _1^{a-1}R_D^{a-1}\Cal S,
$$
where $\gamma _1^{a-1}K_{D,1}^{a-1}$ is a pseudodifferential operator
on $\partial\Omega $ of order 1, hence
$$
\aligned
\gamma _1^{a-1}K_{D,1}^{a-1}\colon
H^{s-a+\frac12}(\partial\Omega )&\to
H^{s-a-\frac12}(\partial\Omega ) \text{ for }s\in\R,\\
\gamma _1^{a-1}R_D^{a-1}\Cal S\colon
H^{s-a+\frac12}(\partial\Omega )&\to C^\infty (\partial\Omega )\text{
for }s>a-\tfrac32,
\endaligned
$$
so that $S_{DN}$ in fact maps:
$$
S_{DN}\colon
H^{s-a+\frac12}(\partial\Omega )\to
H^{s-a-\frac12}(\partial\Omega ) \text{ for }s>a-\tfrac32.\tag4.26
$$

As a byproduct, this can be used to extend the definition of $\gamma _1^{a-1}$
on $Z^s_P$ to lower values of $s$: For $z\in Z^s_P$, we can write
$$
\gamma _1^{a-1}z=S_{DN}\gamma _0^{a-1}z;\tag4.27
$$
this equation, valid originally for $s>a+\frac12$, extends (by
continuity) as a
definition of  $\gamma _1^{a-1}z$ to $s>a-\frac32$;
$$
\gamma _1^{a-1}\colon Z^s_P\to H^{s-a-\frac12}(\partial\Omega )\text{
for }s>a-\tfrac32.\tag4.28
$$
 In particular this
includes $ Z^0_P$, so $\gamma _1^{a-1}$ is well-defined on
$D(\Pma)=H^{a(2a)}(\comega)\dotplus Z^0_P$;
$$
\gamma _1^{a-1}\colon D(\Pma)\to H^{-a-\frac12}(\partial\Omega ).\tag4.29
$$

We have shown:

\proclaim{Proposition 4.7} Let $P$ satisfy Assumption {\rm 4.2}. The
Dirichlet-to-Neumann operator $S_{DN}$ {\rm (4.25)} maps continuously
as in {\rm (4.26)}. The Neumann trace operator $\gamma _1^{a-1}$
extends to continuous operators as described in {\rm (4.28), (4.29)}.  
\endproclaim

\subsubhead 4.2 Green's formulas\endsubsubhead

When $P$ satisfies Assumption 4.1 with $a>\frac12$, there is the following
Green's formula:   For $u,v\in H^{(a-1)(2a)}(\comega)$,
$$
(Pu,v)_{L_2(\Omega )}-(u,P'v)_{L_2(\Omega )}=
(\nu _1u,\gamma _0^{a-1}v)_{L_2(\partial\Omega )}-(\gamma _0^{a-1}u, \nu' _1v)_{L_2(\partial\Omega )};\tag4.30
$$
here
$$
\nu _1u=s_0\gamma _1^{a-1}u,\quad \nu _1'u=\overline s_0\gamma _1^{a-1}u+\Cal
B\gamma _0^{a-1}u,  \tag4.31
$$
where $s_0(x)=p_0(x,\nu (x))$ at the points $x\in\partial\Omega $ with
 inner normal
 $\nu (x)$, and $\Cal B$ is a certain
 pseudodifferential operator on $\partial\Omega $ of order $1$.
This is a special case of the formula
shown in \cite{G18, Th.\ 4.4}, which also has formulations in terms of dualities,
showing the validity of the formula for $u,v\in H^{(a-1)(s)}(\comega)$,
$s>a+\frac12$.

For the extension theory it is important to extend Green's formula even further,
allowing different regularity requirements on $u$ and $v$. In \cite{G68} on
differential operators, this
was based on the reults of Lions and Magenes in \cite{LM68}; the present
results for nonlocal operators will be based on \cite{G18} with the
above supplements.
The sesquilinear duality $\ang{\varphi
,\psi }_{H^s(\partial\Omega ),H^{-s}(\partial\Omega )}$ will be written for short as $\ang{\varphi
,\psi }_{s,-s}$.

\proclaim{Theorem 4.8} Let  Assumption {\rm 4.2} hold. For $u\in
D(\Pma)$, $v\in H^{(a-1)(2a)}$, there holds the Green's formula
$$
(Pu,v)_{L_2(\Omega )}-(u,P'v)_{L_2(\Omega )}=\ang{\nu _1u,\gamma
_0^{a-1}v}_{-a-\frac12,a+\frac12}-\ang{\gamma _0^{a-1}u, \nu'
_1v}_{-a+\frac12, a-\frac12}.\tag4.32
$$

\endproclaim

\demo{Proof}
Recall that $H^{(a-1)(2a)}(\comega)\subset D(\Pma)$. Note furthermore that
$$
H^{(a-1)(2a)}(\comega)=H^{a(2a)}(\comega)\dotplus Z^{2a}_{P}.\tag4.33
$$
 This is so, since when $u\in H^{(a-1)(2a)}(\comega)$, its component
 $u_\gamma $ is in $H^{a(2a)}(\comega)$  and $u_\zeta $ is in
 $Z^0_P\cap H^{(a-1)(2a)}(\comega)=Z^{2a}_P$; cf.\ (4.17), and all
 such components are reached from  $H^{(a-1)(2a)}(\comega)$. Moreover,
 $Z^{2a}_P$ is dense in $Z^0_P$ (cf.\ (4.19)),
 %seen e.g.\ from the denseness of
 %$H^{a+\frac12}(\partial\Omega )$ in   $H^{-a+\frac12}(\partial\Omega
 %)$, carried over to the nullspaces by $K_D^{a-1}$). Consequently,   
so $H^{(a-1)(2a)}(\comega)$ is dense in $D(\Pma)$.

 When $u,v\in H^{(a-1)(2a)}(\comega)$, the formula (4.30) may be
 written as in (4.32).
 %,as
%$$
%(Pu,v)_{L_2(\Omega )}-(u,P'v)_{L_2(\Omega )}=\ang{\nu _1u,\gamma
%_0^{a-1}v}_{-a-\frac12,a+\frac12}-\ang{\gamma _0^{a-1}u, \nu'
%_1v}_{-a+\frac12, a-\frac12}.\tag4.20b
%$$
Now let $u\in D(\Pma)$, $v\in H^{(a-1)(2a)}(\comega) $. Let $u_n$ be a
sequence in $H^{(a-1)(2a)}(\comega)$ converging to $u$ in
$D(\Pma)$. The formula (4.32) holds with $u$ replaced by
$u_n$. By the continuity of the  mappings
\comment
$$
\gamma _0^{a-1}\colon
D(\Pma)\to H^{-a+\frac12}(\partial\Omega ),\quad \gamma _1^{a-1}\colon
D(\Pma)\to H^{-a-\frac12}(\partial\Omega ),\tag4.20c
$$
\endcomment
 (4.21), (4.28), the formula with $u_n$ converges to the
formula with $u$ for $n\to\infty $.\qed
\enddemo

Let Assumption 4.2 hold. In the following, we shall use the short
notation for the maximal nullspaces:
$$
Z^0_P=Z,\quad Z^0_{P'}=Z'.\tag4.34
$$
Besides the Poisson-type operator $K_D^{a-1}$, we shall also need the
analogous operator $K_D^{a-1,\prime}$ solving the problem
$$
r^+P'u=0\text{ on }\Omega , \quad \gamma _0^{a-1}u=\varphi \text{ on
}\partial\Omega ,\quad \supp u\subset \comega;\tag4.35
$$
(well-defined since $P'_\gamma = (P_\gamma )^*$ is bijective).
%Under the full hypothesis Assumption 4.2
Then we define, besides
$S_{DN}=\gamma _1^{a-1}K_D^{a-1}$, the Dirichlet-to-Neumann operators
$$
S'_{DN}=\gamma _1^{a-1}K_D^{a-1,\prime},\quad S_{DN_1}=\nu _1K_D^{a-1},\quad S'_{DN_1}=\nu '_1K_D^{a-1,\prime};\tag4.36
$$
note that $S_{DN_1}=s_0S_{DN}$, $S'_{DN_1}=\ol s_0 S'_{DN}+\Cal B$.
They are all of the form of a pseudodifferential operator of order 1 plus
a (smoothing) operator going from $H^{s-a+\frac12}(\partial\Omega )$ to
$C^\infty (\partial\Omega )$ for $s>a-\frac32$ (like $S_{DN}$
defined in (4.25)ff.).

We shall now define the reduced Neumann trace operators on $D(\Pma)$
resp.\ $D(\Pma')$
by
$$
\Gamma =  \nu _1-S_{DN_1}\gamma _0^{a-1},\quad \Gamma ' =  \nu '_1-S'_{DN_1}\gamma _0^{a-1}.
\tag4.37
$$

%There holds:

\proclaim{Theorem 4.9} Let $P$ satify Assumption {\rm 4.2}, and let
 $\Omega $ be a smooth bounded open subset of $\rn$.
 The  {\bf  reduced Neumann trace operators} $\Gamma $  and $\Gamma '$ satisfy
%  $\Gamma $ on $D(\Pma)$ by 
$$
\aligned
\Gamma &= \nu _1-S_{DN_1}\gamma _0^{a-1}= \nu _1P_\gamma ^{-1}\Pma
\colon D(\Pma)\to  H^{a-\frac12}(\partial\Omega  ),\\
\Gamma '&= \nu '_1-S'_{DN_1}\gamma _0^{a-1}= \nu '_1(P^*_\gamma )^{-1}\Pma'
\colon D(\Pma')\to  H^{a-\frac12}(\partial\Omega  );
\endaligned
\tag4.38$$
they are  continuous and surjective, and vanish on $Z$ resp.\ $Z'$.
Moreover there holds the {\bf  modified Green's formula}: 
$$( Pu,v)-(u, P'v)=\ang{\Gamma u,\gamma _0^{a-1}v}_{a-\frac12,-a+\frac12}-\ang{\gamma _0^{a-1}u,
\Gamma 'v}_{-a+\frac12,a-\frac12}, \tag4.39$$
valid for all $u\in D(\Pma)$,  $v\in D(\Pma')$.
In particular,
$$( Pu,z)=\ang{\Gamma u,\gamma _0^{a-1}z}_{a-\frac12,-a+\frac12},\text{ when }u\in
D(\Pma), \; z \in Z'.\tag4.40
$$
\endproclaim

%[hertil]

\demo{Proof}
%The proof follows the same pattern as the proof of
%Theorem 3.1, with $\rnp$ replaced by $\Omega $, so we can be brief.
The second formulation of $\Gamma $ follows since
when $u=v+z$ with $v=P_\gamma
^{-1}\Pma u$ and $z\in Z$, 
$$
S_{DN_1}\gamma _0^{a-1}u=
S_{DN_1}\gamma _0^{a-1}z=\nu _1z=\nu _1(u-v)= \nu 
_1u-\nu  _1P_\gamma ^{-1}\Pma u.
$$
Here $P_\gamma ^{-1}\Pma$ maps $D(\Pma)$ surjectively to $H^{a(2a)}(\comega)$, which is
mapped by $\nu  _1=s_0\gamma _1^{a-1}$ to $ H^{a-\frac12}(\partial\Omega )$. The
surjectiveness of the last mapping follows from the fact that $\gamma
_1^{a-1}u=\gamma _0^au$ when $u\in H^{a(2a)}(\comega)$, and $\gamma
_0^{a}$ is known to be surjective from
$H^{a(2a)}(\comega)$ to $ H^{a-\frac12}(\partial\Omega )$; cf.\
\cite{G19, (3.28), Cor.\ 3.5}.

Now let $u\in D(\Pma)$, $z\in Z'$. Then 
$$
\aligned
(Pu,z)&=(Pu_\gamma ,z)=(Pu_\gamma ,z)-(u_\gamma ,P'z)\\
&=\ang{\nu _1u_\gamma ,\gamma
_0^{a-1}z}_{a-\frac12,-a+\frac12}-\ang{\gamma _0^{a-1}u_\gamma ,\nu
'_1z}_{a+\frac12,-a-\frac12}=\ang{\nu _1u_\gamma ,\gamma
_0^{a-1}z}_{a-\frac12,-a+\frac12}\\
&=\ang{\nu _1P_\gamma ^{-1}\Pma u ,\gamma _0^{a-1}z}_{a-\frac12,-a+\frac12}=\ang{\Gamma u ,\gamma _0^{a-1}z}_{a-\frac12,-a+\frac12},
\endaligned
$$
using Theorem 4.8 and the fact that $P'z=0$, $\gamma _0^{a-1}u_\gamma
=0$. This shows (4.40).

(4.39) follows, since for $u\in D(\Pma)$, $v\in D(\Pma')$,
$$
( Pu,v)-(u, P'v)=(Pu,v_{\zeta '})-(u_\zeta,P'v)=
\ang{\Gamma u,\gamma _0^{a-1}v}_{a-\frac12,-a+\frac12}-\ang{\gamma _0^{a-1}u,
\Gamma 'v}_{-a+\frac12,a-\frac12},$$
using that $(Pu,v_{\gamma '})-(u_\gamma,P'v)=0$ by Theorem 4.8. \qed
\enddemo

The theorem was originally proved (in the situation of differential
operators) in \cite{G68, Th.\ III.1.2}.

\subhead 5.  Extension theory for general fractional operators
\endsubhead

\subsubhead 5.1 Abstract results
\endsubsubhead

We are now in a position to work out the general theory of extensions. First we
formulate the abstract version for nonsymmetric operators
(generalizing Theorem 1.1); it was shown originally in
\cite{G68}, and is reproduced in \cite{G09, Ch.\ 13}.

The basic assumption is

\proclaim{Assumption 5.1} In a Hilbert space $H$ there are given
closed, densely defined operators $\Pma$, $P_\gamma $, $\Pmi$,
$\Pma'$, $\Pmi'$ such that $0\in \varrho (P_\gamma) $ and
$$
\aligned
\Pma=(\Pmi')^*,& \quad \Pma'=\Pmi^*, \\
\Pmi\subset P_\gamma \subset \Pma,&\quad
\Pmi'\subset P_\gamma ^* \subset \Pma'.
\endaligned\tag5.1
$$
\endproclaim

Define the operator families $\Cal M=\{\wP\mid \Pmi\subset
\wP\subset \Pma\}$, $\Cal M'=\{\wP'\mid \Pmi\subset
\wP'\subset \Pmi'\}$, with $\Cal M_c$ resp.\ $\Cal M'_c$ denoting the
closed elements of $\Cal M$ resp.\ $\Cal M'$.
Write $\wP u$ as $Pu$, when $\wP\in\Cal M$,  and $\wP' u$ as $P'u$,
when $\wP\in\Cal M'$. 

The case where $\Pmi=\Pmi'$ and $P_\gamma $ is selfadjoint is the {\it symmetric} case, described
in Theorem 1.1. 

Let
$Z=Z(\Pma)$, $Z'=Z(\Pma')$, and
define the basic non-orthogonal decompositions
$$
D(\Pma)=D(P_\gamma )\dot+ Z,\quad D(\Pma')=D(P_\gamma ^*)\dot+ Z',\tag5.2$$
 denoted $u=u_\gamma +u_\zeta
=\pr_\gamma u+\pr_\zeta u$, where $\pr_\gamma =P_\gamma ^{-1}\Pma$,
 resp.\ $u=u_{\gamma'} +u_{\zeta'}
=\pr_{\gamma '}u+\pr_{\zeta '}u$, where $\pr_{\gamma '}=(P^*_\gamma )^{-1}\Pma'$.

  As usual,  we denote by  $\pr_Xu=u_X$ the {\it orthogonal projection} from $H$ to
$X$. The injection  $X\hookrightarrow H$ is denoted $\inj_X$ (it is
the adjoint of $\pr_X\colon H\to X$).

There holds an ``abstract Green's formula'' for $u\in D(\Pma)$, $v\in D(\Pma')$:
$$
(P u,v) - (u, P'v)=((P u)_{Z'}, v_{\zeta '})-(u_\zeta ,
(P'v)_Z).\tag5.3
$$
It is used to show that when $\wP\in \Cal M_c$, and we define $
 V=\overline{\pr_{\zeta } D(\wP)}$, $ W=\overline{\pr_{\zeta '}
 D(\wP^*)} $,
then
$$
\{\{u_\zeta , (P u)_W\}\mid u\in D(\wP)\}\text{ is a graph,}\tag5.4
$$
defining an operator $T$ from
$D(T)\subset V$ to $W$.

\proclaim{Theorem 5.2}
(\cite{G68}) 
Let Assumption {\rm 5.1} hold. There is a {\rm 1--1} correspondence between the
    operators $\wP\in {\Cal M_c}$ and the closed densely defined
operators $T\colon V\to W$,
   where $V\subset Z$, $W\subset Z'$ (arbitrary closed subspaces), such that
   $\wP$ corresponds to $T\colon V\to W$ if and only if
$$
D(\wP)=\{u\in D(\Pma)\mid \pr_\zeta u\in D(T),\;  (Pu)_W= T\pr_\zeta u\}.\tag5.5
$$
In this correspondence, $ V=\overline{\pr_{\zeta } D(\wP)}$,
$W=\overline{\pr_{\zeta '} D(\wP^*)}$, and
 $\wP^*$ corresponds analogously to $T^*\colon W\to V$.
There holds $Z(\wP)=Z(T)$, $R(\wP)=R(T)+(H\ominus W)$.

In particular,
 $\wP\colon D(\wP)\to H$ is bijective if and only if $T\colon D(T)\to W$ is so, and then 
$$\wP^{-1}=P_\gamma
^{-1}+\inj_{V }T^{-1}\pr_W.\tag5.6$$

One also has
$$
D(\wP)=\{u=v+P_\gamma ^{-1}(Tz+f)+z\mid v\in D(\Pma), \, z\in D(T),\,
f\in Z\ominus W \},\tag5.7
$$ 
where $v$, $z$ and $f$ are uniquely determined from $u$.
\endproclaim

The condition in (5.5)
$$(Pu)_W= T\pr_\zeta u\tag5.8$$ 
is viewed as an ``abstract boundary condition''. 

\subsubhead 5.2 Application to boundary value problems\endsubsubhead

We now consider a pseudodifferential operator $P$ satisfying
Assumption 4.2, and defining operators $\Pma$, $\Pmi$ and $P_\gamma $
in $H=L_2(\Omega )$ where $\Omega $ is a smooth, bounded open set in
$\rn$, as described in Section 4. These operators, along with $\Pma'$
and $\Pmi'$, satisfy Assumption 5.1, so Theorem 5.2 can be applied to
the realizations $\wP\in \Cal M_c$. 

The homeomorphism established in Corollary 4.5 will be used to
formulate the descriptions in Theorem 5.2 of general realizations $\wP$ in
terms of boundary conditions.

Recall the notation $
Z=Z(\Pma)$, equal to $Z^0_P$; $ Z'=Z(\Pma')$, equal to $Z^0_{P'}$. We have from Corollary 4.5 that
 $\gamma _0^{a-1}$ defines homeomorphisms $\gamma _Z$ and
$\gamma _{Z'}$ (acting like $\gamma _0^{a-1}$):
$$
\gamma _Z\colon Z\simto H^{-a+\frac12}(\partial\Omega ),\quad \gamma
_{Z'}\colon Z'\simto H^{-a+\frac12}(\partial\Omega ), \tag5.9
$$
with inverses $\gamma _Z^{-1}$ resp.\ $\gamma _{Z'}^{-1}$ acting like
$K_D^{a-1}$ resp.\ $K_D^{a-1,\prime}$, in the sense that
$$
K_D^{a-1}=\inj_{Z }\gamma _Z^{-1},\quad K_D^{a-1,\prime}=\inj_{Z' }\gamma _{Z'}^{-1}.
$$

 For a closed subspace
$V\subset Z$, let $X=\gamma _0^{a-1} V\subset H^{-a+\frac12}(\partial\Omega  )$. Here the
restriction of $\gamma _0^{a-1}$ is denoted $\gamma _V$;
$$
\gamma _V\colon V\simto X,\tag5.10
$$
with a similar notation for $Y=\gamma _0^{a-1}W$.
%and $\lambda $-dependent cases.
The map $\gamma _V\colon V\simto X$ has the adjoint $\gamma _V^*\colon X^*\simto
V$, where $X^*$ denotes the antidual space of $X$ (with a duality
consistent with the scalar product in $L_2(\partial\Omega  )$).
%when
%applied toel ements that come from 
%$ L_2(\partial\Omega  )$. The duality is written $(\psi ,\varphi )_{X^*,X}$.
Denote $$
K_{\gamma
  ,X}= \inj_{V }\gamma _V^{-1}\colon X\to V\subset H;\tag5.11
$$ 
it equals $K_D^{a-1}$ when $X=H^{-a+\frac12}(\partial\Omega )$.
There is a similar definition of $ K'_{\gamma
  ,Y}= \inj_{W }\gamma _W^{-1}\colon Y\to W\subset H$, 
it equals $K_D^{a-1,\prime}$ when $Y=H^{-a+\frac12}(\partial\Omega )$.

With this notation, a given $T\colon V\to W$ is carried over to a closed, densely 
defined operator $L\colon  X\to
Y^*$ by the  definition
$$
L=(\gamma _W^{-1})^*T\gamma _V^{-1},\quad D(L)=\gamma _V D(T);\tag5.12
$$
this is expressed in the diagram
$$
\CD
V     @>\sim>  \gamma _V   >    X\\
@VTVV           @VV  L  V\\
   W  @> \sim > (\gamma _W^{-1})^*>   Y^*\endCD \tag5.13
 $$

Now let $\wP$ be a closed operator lying between $\Pmi$ and $\Pma$,
so $\wP\in\Cal M_c$.
The abstract boundary condition (5.9) for $\wP$ may be written:
$$
(Pu,w)=(Tu_\zeta ,w), \text{ all }w\in W.   \tag5.14
$$
The left-hand side equals $(\Gamma u,\gamma _0^{a-1}
w)_{a-\frac12,-a+\frac12}$ by (4.40). 
The right-hand side equals
$$
(Tu_\zeta ,w)=(T\gamma _V^{-1}\gamma _0^{a-1}u, \gamma _W^{-1}\gamma
_0^{a-1}w)=\ang{L\gamma _0^{a-1}u,\gamma _0^{a-1}w}_{Y^*,Y},\tag5.15
$$
by definition of $L$ (it is used that when $u_\zeta \in V$,
$u_\zeta=\gamma _V^{-1}\gamma _Vu_\zeta $  $=\gamma _V^{-1}\gamma _0^{a-1}u $).

Hence (5.14) may be written
$$
\ang{\Gamma u,\gamma _0^{a-1}
w}_{a-\frac12,-a+\frac12}=\ang{L\gamma _0^{a-1}u,\gamma _0^{a-1}w}_{Y^*,Y},\text{ all
}w\in W.\tag5.16
$$

The injection $\inj_Y\colon  Y\to H^{-a+\frac12}(\partial\Omega )$ has as adjoint the mapping
$\inj _{Y}^*\colon  H^{a-\frac12}(\partial\Omega )\to Y^*$ that sends a functional $\psi $
on $H^{-a+\frac12}(\partial\Omega )$ over into a functional $\inj_Y^*\psi $ on $Y$ by:
$$
\ang{\inj_Y^*\psi ,\varphi }_{Y^*,Y}=\ang{\psi ,\varphi
}_{a-\frac12,-a+\frac12}\text{ for all }\varphi \in Y. \tag5.17
$$

Then (5.16) may be rewritten as
$$
\inj_Y^*\Gamma u = L\gamma _0^{a-1}u,\tag5.18
$$
or, when we use that $\Gamma =\nu _1-S_{DN_1}\gamma _0^{a-1}$,
$$
\inj_Y^*\nu _1 u= (L+\inj_Y^*S_{DN_1})\gamma _0^{a-1}u.\tag5.19
$$
This is the boundary condition derived from (5.8), when $\wP$
corresponds to $T\colon V\to W$ by Theorem 5.2, carried over to $L\colon X\to Y^*$  by (5.12). 

Then Theorem 5.2 implies:

\proclaim{Theorem 5.3} Let $P$ satisfy Assumption {\rm 4.2}.
There is a {\rm 1--1} correspondence between the
   operators $\wP\in {\Cal M_c}$ and the closed densely defined
operators $L\colon X\to Y^*$,
   where $X$ and $Y$ are closed subspaces of $H^{-a+\frac12}(\partial\Omega )$, such that
   $\wP$ corresponds to $L\colon X\to Y^*$ if and only if
$
D(\wP)$ consists of the functions in $ D(\Pma)$ for which 
$$
\gamma _0^{a-1} u\in D(L),\quad \inj_Y^*\nu _1 u= (L+\inj_Y^*S_{DN_1})\gamma _0^{a-1}u. \tag 5.20
$$
In this correspondence, $ X=\overline{\gamma _0^{a-1} D(\widetilde P)}$,
$Y=\overline{\gamma _0^{a-1} D(\widetilde P^*)}$, and 
 $\wP^*$ corresponds analogously to $L^*\colon Y\to X^*$.
There holds $Z(\wP)=\inj_V\gamma _V^{-1}Z(L)$, $R(\wP)=\gamma _W^*R(L)+(H\ominus
W)$. % cf.\ {\rm (5.4), (5.5)}.

 The operator $\wP\colon D(\wP)\to H$ is bijective if and only if $L\colon D(L)\to Y^*$ is so, and then 
$$\wP^{-1}=P_\gamma
^{-1}+\inj_{V }\gamma _V^{-1}L^{-1}\gamma _W^*\pr_W=P_\gamma ^{-1}+K_{\gamma ,X}L^{-1}(K'_{\gamma ,Y})^*.\tag5.21$$
\endproclaim

This consequence of Theorem 5.2 was shown in a version for
elliptic differential operators in \cite{G68}.

\subsubhead 5.3 Neumann-type conditions\endsubsubhead

In the case where $Y=H^{-a+\frac12}(\partial\Omega )$, i.e., $W=Z'$, the map $\inj_Y^*$
is superfluous, and the second condition in (5.20) takes the form
$$
\nu _1u=(L+S_{DN_1})\gamma _0^{a-1}u.\tag5.22
$$
When also $X=H^{-a+\frac12}(\partial\Omega )$, we say that $\wP$ represents 
 a {\it Neumann-type condition}
$$
\nu _1u=C\gamma _0^{a-1}u; \text{ here }C=L+S_{DN_1} \text{ on }D(L).\tag5.23
$$
In this case, $L$ can act like a pseudodifferential
operator, namely when $C$ (in the condition  $\nu _1u=C\gamma
_0^{a-1}u$) is a differential or pseudodifferential operator. 

Let us consider the operators from a slightly different point of view, where $C$ is a {\it given} first-order differential or
pseudodifferential operator on $\partial\Omega$, and we {\it define}
$\wP$ by
$$
D(\wP)=\{u\in D(\Pma)\mid \nu _1u=C\gamma
_0^{a-1}u\},\tag5.24
$$
where $\gamma _0^{a-1}$ and $\nu_1$ are considered as mappings from
$D(\Pma)$ to $H^{-a+\frac12}(\partial\Omega )$ resp.\ $H^{-a-\frac12}(\partial\Omega )$.
We shall discuss the corresponding operator $L\colon X\to Y^*$.
Since $$
\{\gamma_0^{a-1}u,\nu_1u\}\colon H^{(a-1)(2a)}(\comega)\to
H^{a+\frac12}(\partial\Omega)\times H^{a-\frac12}(\partial\Omega),
$$
$D(L)=\gamma_0^{a-1}D(\wP)\supset
H^{a+\frac12}(\partial\Omega)$. Then since $H^{a+\frac12}(\partial\Omega)$ is dense in $H^{-a+\frac12}(\partial\Omega)$,
$X=H^{-a+\frac12}(\partial\Omega)$. By use of Green's formula (4.32) it is checked
that the adjoint $\wP^*$ extends the realization of
$P'$ with domain consisting of the functions $v\in H^{(a-1)(2a)}(\comega)$
satisfying $$
\nu_1'v=C^*\gamma_0^{a-1} v,\tag5.25$$
so also $Y=H^{-a+\frac12}(\partial\Omega)$.
Thus we are in the case of Neumann-type boundary conditions, so by
comparison with (5.23), it is seen that $L$ acts like
$C-S_{DN_1}$.

The domain $D(L)$ equals
$$
D(L)=\{\varphi \in H^{-a+\frac12}(\partial\Omega )\mid
(C-S_{DN_1})\varphi \in H^{a-\frac12}(\partial\Omega )\}.\tag 5.26
$$
It
may not be easy to determine more exactly. Note that $L$ is used as a  map
from its domain in $H^{-a+\frac12}(\partial\Omega)$  to $H^{a-\frac12}(\partial\Omega)$, 
although it acts like a
ps.d.o.\ of order 1.
One case is clear, though: If $C-S_{DN_1}$ is {\it
elliptic} of order 1, then $L\varphi \in H^{a-\frac12}(\partial\Omega)$ implies 
$\varphi \in H^{a+\frac12}(\partial\Omega)$; in this case $D(L)=
H^{a+\frac12}(\partial\Omega)$. Moreover, $D(\wP)\subset
H^{(a-1)(2a)}(\comega )$.% A check of the boundary symbol rules shows that
This is precisely the case where one would say that the system $\{P,\nu_1-C\gamma_0^{a-1}\}$ is
{\it elliptic}. Thus there holds:

\proclaim{Theorem 5.4} Let $P$ satisfy Assumption {\rm 4.2}. Let $C$ be a first-order differential or
pseudodifferential operator on $\partial\Omega $ and define the realization
$\wP$ of $P$ by {\rm (5.24)}. Then if $C-S_{DN_1}$ is 
elliptic of order $1$, the operator $L\colon X\to Y^*$ corresponding to $\wP$ by
Theorem {\rm 5.3} acts like $C-S_{DN_1}$ and has
$$
X=Y=H^{-a+\frac12}(\partial\Omega ),\quad D(L)=H^{a+\frac12}(\partial\Omega ).\tag5.27
$$
Moreover, $D(\wP)\subset H^{(a-1)(2a)}(\comega )$. We then say that
$\wP$ is elliptic.

Also 
the adjoint $\wP^*$ then has domain contained in $H^{(a-1)(2a)}(\comega )$,
and $D(L^*)=H^{a+\frac12}(\partial\Omega )$.

\endproclaim

The statements on adjoints follow since $L^*=(C -S_{DN_1})^*$ is
likewise elliptic of order 1.

The operator $S_{DN_1}$ itself will often be elliptic (its principal
symbol is described in \cite{G18, Sect.\ 6}). Recall that it equals             
$-a\ang{D'}$ in the case of $(1-\Delta )^a$ on $\rnp$; clearly
elliptic (and bijective). When $S_{DN_1}$ is elliptic, a {\it Robin
condition} $\nu _1u=b\gamma _0^{a-1}u$, with a smooth function $b(x)$ on
$\partial\Omega $, will be elliptic, since $L$ acts like $b-S_{DN_1}$
with principal symbol equal to that of $-S_{DN_1}$.

\proclaim{Corollary 5.5} Let $P$ satisfy Assumption {\rm 4.2}, and assume
that the Dirichlet-to-Neumann operator $S_{DN_1}$ is elliptic of order
$1$. Let $b\in C^\infty (\partial\Omega )$. Then the realization $\wP$ determined by the Robin condition
$$
\nu _1u=b\gamma _0^{a-1}u \tag5.28
$$
has domain  $D(\wP)\subset H^{(a-1)(2a)}(\comega)$, and the corresponding operator
$L\colon X\to Y^*$ acts like $b-S_{DN_1}$ with $X,Y,D(L)$ satisfying {\rm (5.27)}.
\endproclaim

In the case of Theorem 5.4, when $L$ is bijective, the formula (5.21) takes the form
$$\wP^{-1}=P_\gamma ^{-1}+K_{\gamma }L^{-1}(K'_{\gamma })^*,\tag5.29$$
where all ingredients have a pseudodifferential structure.

\subsubhead 5.4 Lower boundedness \endsubsubhead

When $P$ is strongly elliptic (cf.\ (4.1)), $P_\gamma $ is lower
bounded, and one can investigate the possible lower boundedness of
realizations $\wP$. The lower bound $m(B)$ of an operator in a Hilbert
space $H$ is
defined as
$$
m(B )=\inf\{\operatorname{Re}(Bu,u)\mid u\in D(B),
\|u\|^2_{H}=1\} ;\tag5.30
$$
it is $\ge -\infty $, and $B$ is said to be lower bounded when
$m(B)>-\infty $. The papers \cite{G70} and \cite{G74} give a thorough
analysis of the relation between lower boundedness of $\wP$ and of $T$,
partly described via considerations of variational operators, in the
symmetric case where $P_\gamma $ is selfadjoint with $m(P_\gamma )>0$.
Some of the basic ingredients are presented in \cite{G09, Ch.\ 13}. The case
where $P_\gamma $ is not selfadjoint but still has $m(P_\gamma )>0$ is
also analysed in \cite{G74}, solved by more complicated formulas.

We shall here use the existing abstract theory in the symmetric case with
$m(P_\gamma )>0$, showing some of its consequences for the relation
between $\wP$ and $L$ for our fractional-order operators $P$.

The definition of $P_\gamma $ via sesquilinear forms is explained in
detail in \cite{G23, Sect.\ 4}, which we can rely on here. Let $P$ satisfy
Assumption 4.2 and (4.1). Define the sesquilinear form 
$$
s(u,v)=\int_\Omega Pu\, \bar v\, dx,\tag5.31
$$
first for $u,v\in C_0^\infty (\Omega )$, then extended by closure to a
continuous sesquilinear form on $\dot H^a(\comega)$. Since $P$ is
strongly elliptic, the form is coercive:
$$
\operatorname{Re}s(u,u)\ge c\|u\|^2_{\dot H^a(\comega)}-\beta
\|u\|^2_{L_2(\Omega )},\text{ with }c>0 \text{ and }\beta \in{\Bbb R}.\tag5.32
$$
The form defines via the Lax-Milgram lemma (as presented e.g.\ in
\cite{G09, Sect.\ 12.4}) the realization  $P_\gamma
$, acting like $r^+P$ and with domain
$$
D(P_\gamma )=\{u\in \dot H^a(\comega)\mid r^+Pu\in L_2(\Omega )\},\tag5.33
$$
and satisfying 
$$
\operatorname{Re}(Pu,u)\ge c\|u\|^2_{\dot H^a(\comega)}-\beta
\|u\|^2_{L_2(\Omega )}\text{ for }u\in D(P_\gamma )\tag5.34
$$
with the same constants as in (5.32). Since $\|u\|_{\dot H^a}\ge
\|u\|_{L_2}$, one has in particular that
$$
\operatorname{Re}(Pu,u)\ge (c-\beta )\|u\|^2_{L_2(\Omega )}\text{ for }u\in D(P_\gamma ).\tag5.35
$$
The regularity theory valid under Assumption 4.2 shows that the domain satisfies
$$
D(P_\gamma )=H^{a(2a)}(\comega).\tag5.36
$$

Restrict the attention to the symmetric case where $P=P'$. Here
$s(u,u)$ is real, and $P_\gamma $ is selfadjoint. It is then in fact
the {\it  Friedrichs extension} of $\Pmi$ (recall that $\Pmi=$ closure of
$P_{00}$ with domain  $C_0^\infty (\Omega )$), since
$\dot H^a(\comega)$ is the closure of  $C_0^\infty (\Omega )$ with
respect to the norm $(s(u,u)+\beta \|u\|^2_{L_2})^\frac12$, and
$D(P_\gamma )\subset \dot H^a(\comega)$; cf.\ \cite{G09, Cor.\ 12.25}.

To sum up, there holds:

\proclaim{Proposition 5.6} Let $P$ be strongly elliptic satisfying
 Assumption {\rm 4.2}. Then the Dirichlet realization $P_\gamma $
 satisfies a coerciveness inequality {\rm (5.34)}. In particular,
 $P_\gamma $ is lower bounded with $m(P_\gamma )\ge c-\beta $.

If $P$ is
 symmetric (hence $P_\gamma $ is selfadjoint) and $m(P_\gamma )>0$,
 then $P_\gamma $ equals the Friedrichs
 extension of $\Pmi$. 
\endproclaim

Cases where $P_\gamma $ is selfadjoint with $m(P_\gamma )>0$ are
$P=(-\Delta )^a$ and, more generally, $P=A^a$, where $A$ is a strongly
elliptic selfadjoint second-order differential operator for which
$(A^au,u)>0$ on $C_0^\infty (\Omega )$ when $u\ne 0$.

Assume in the following that $P_\gamma $ is selfadjoint with
$m(P_\gamma )>0$.
Consider a realization $\wP$ for which $V\subset W$. Then as in (1.11),
$$
\aligned
(Pu,v)&=(Pu_\gamma ,v_\gamma )+(Tu_\zeta ,v_\zeta) \text{ for }u,v\in
D(\wA);\text{ in particular}\\
\operatorname{Re}(Pu,u)&=(Pu_\gamma ,u_\gamma )+\operatorname{Re}(Tu_\zeta ,u_\zeta) \text{ for }u\in
D(\wA).
\endaligned
\tag5.37
$$
This is the point of departure for a study of the relation between
coerciveness of $\wP$ and $T$, and lower boundedness.

The coerciveness and the relation between  associated sesquilinear
forms for $\wP$ and $T$ is studied in detail in \cite{G70} (the basic steps explained
again in \cite{G09, Sect.\ 13.3}), and conditions for positivity,
nonnegativity and lower boundedness are addressed both in \cite{G70}
and \cite{G74}. The latter paper completes the discussion of
large negative lower bounds, and moreover gives results in
nonsymmetric situations ($P\neq P'$).

We go directly to the result on semiboundedness  from \cite{G74, Th.\
2.12}:

\proclaim{Theorem 5.7} \cite{G74} Let Assumption {\rm 5.1} hold, with
$\Pma=\Pma'$ and $P_\gamma $ selfadjoint with  $m(P_\gamma
)>0$, and assume that $P_\gamma $ is the Friedrichs extension of $\Pmi$ and has
compact inverse. Let
 $\wP\in \Cal M_c$ correspond to $T\colon V\to W$ as in Theorem
{\rm 5.2}. Then
\roster
\item $m(\wP)>-\infty $ if and only if $V\subset W$ and $m(T)>-\infty
$.
\item $m(\wP)\ge 0 $ if and only if $V\subset W$ and $m(T)\ge 0
$.
\item $m(\wP)> 0 $ if and only if $V\subset W$ and $m(T)> 0
$.
\endroster
\endproclaim

This statement  translates readily to the concrete boundary conditions
considered in Theorem 5.3. When $V\subset W$, hence  $X\subset Y$, and
$T\colon V\to W$ corresponds to $L\colon X\to Y^*$, then for $v\in
D(T)$, $w\in Y$,
$$
(Tv,w)=\ang{L\varphi ,\psi }_{Y^*,Y}, \quad \varphi =\gamma _0^{a-1}v,\;\psi =\gamma _0^{a-1}w;\tag5.38
$$
 cf.\
(5.15). We then define
$$
m_Y(L)=\inf\{\ang{L\varphi ,\varphi }_{Y^*,Y}\mid \varphi \in
D(L)\text{ with }\|\varphi \|_{H^{-a+\frac12}(\partial\Omega )}=1\},\tag5.39
$$
noting that $m_Y(L)$ is proportional to $m(T)$, since $\|v
\|_{L_2(\Omega )}$ for $v\in Z$ is proportional to $\|\gamma
_0^{a-1}v\|_{H^{-a+\frac12}(\partial\Omega )}$, the norm on $Y$.
Then we conclude:

\proclaim{Theorem 5.8} Let $P$ be symmetric, satisfying Assumption
{\rm 4.2} and {\rm (4.1)}, and assume that $m(P_\gamma )>0$. Let the
closed realization $\wP$ correspond to $L\colon X\to Y^*$ as in Theorem
{\rm 5.3}. Then
\roster
\item $m(\wP)>-\infty $ if and only if $X\subset Y$ and $m_Y(L)>-\infty
$,
\item $m(\wP)\ge 0 $ if and only if $X\subset Y$ and $m_Y(L)\ge 0
$,
\item $m(\wP)> 0 $ if and only if $X\subset Y$ and $m_Y(L)> 0$.
\endroster
\endproclaim

\demo{Proof} By Proposition 5.6, the assumptions assure that $P_\gamma
$ is the Friedrichs extension of $\Pmi$; it has compact inverse since
$D(P_\gamma )\subset \dot H^a(\comega)$ and $\Omega $ is bounded. Then
Theorem 5.7 is applicable and leads to the result by the passage from
$T$ to $L$. \qed 
\enddemo

Let us draw some conclusions in the case of elliptic Neumann-type
boundary conditions.

Recall from the pseudodifferential theory that for a classical
ps.d.o.\ $B$ of order $r\in\R$ defined on a compact  manifold such as $\partial\Omega $, the
principal symbol $b_0(x',\xi ')$ (homogeneous in $\xi '$ of degree
$r$) has a invariant meaning on the cotangent bundle
$T^*(\partial\Omega )\setminus 0$.  $B$ has
the regularity property 
$$
Bu\in H^s(\partial\Omega )\iff u\in H^{s-r}(\partial\Omega )
$$
if and only if $b_0(x',\xi ')\ne 0$ for all $(x',\xi ')\in
T^*(\partial\Omega )\setminus 0$ (i.e., is elliptic). As accounted for in \cite{G70,
Sect.\ 5}, there holds moreover:

\proclaim{Lemma 5.9} When $B$ is a classical ps.d.o.\ of order $r>0$ on
$\partial\Omega $, it satisfies a coerciveness inequality with
$c_1>0$, $\beta _1\in \R$,
$$
\operatorname{Re}(B\varphi ,\varphi )\ge c_1\|\varphi \|^2_{H^{r/2}}-\beta
_1\|\varphi \|^2_{H^{r/2-1/2}} , \quad \varphi \in C^\infty (\partial\Omega ),\tag5.40
$$
if and only if the principal symbol satisfies
$$
\operatorname{Re}b_0(x',\xi ')\ge c_2|\xi '|^r\tag5.41
$$
with $c_2>0$.
\endproclaim

The sufficiency of (5.41) for having (5.40) is known as G\aa{}rding's
inequality, the necessity requires some additional considerations.

\proclaim{Theorem 5.10} Let $P$ be as in Theorem {\rm 5.8}. Consider the
realization $\wP$ defined by a Neumann-type boundary condition
$$
\nu _1u=C\gamma _0^{a-1}u,\tag5.42
$$
where $C$ is a pseudodifferential operator on $\partial\Omega $ of
order $1$ such that
$
L=C-S_{DN_1}
$
is selfadjoint elliptic of order $1$.
Then $\wP$ is as in Theorem {\rm 5.4} and is selfadjoint, and moreover:

$\wP$ is lower bounded if and only if the principal symbol $l_0(x',\xi
')$ of $L$ is positive  for $|\xi '|\ne 0$.
\endproclaim

\demo{Proof} Theorem 5.4 assures that $\wP$ corresponds to $L$,
selfadjoint, elliptic of order 1 with
$D(L)=H^{a+\frac12}(\partial\Omega )$.
By the assumption of ellipticity, the principal symbol $l_0(x',\xi ')$,
real and homogeneous of order 1 in $\xi '$, is nonzero for $|\xi '|\ne
0$.

Then it is either entirely positive, or assumes
negative values at some nontrivial points $(x',\xi ')$.
In case it is positive throughout, $L$ satisfies in view of 
Lemma 5.9 (the G\aa{}rding inequality)
$$
\operatorname{Re}(L\varphi ,\varphi )\ge c_1\|\varphi \|^2_{H^\frac12}-\beta
_1\|\varphi \|^2_{H^{0}}\ge -\beta
_2\|\varphi \|^2_{H^{\frac12-a}}, \tag5.43
$$
so $m_{H^{\frac12-a}}(L)>-\infty $.

In case $l_0(x',\xi ')$ is not positive throughout $T^*(\partial\Omega
)\setminus 0$,
$l_0(x',\xi ')$ cannot, because of
the ellipticity, take both positive and negative values when $(x',\xi ')$ runs in a connected
subset of $T^*(\partial\Omega )\setminus 0$; negativity only occurs
if
$l_0$ is negative over at least one connected componenet $U$ of $\partial\Omega $. In
that case, the restriction $L_U$ of $L$ to $U$ has $-L_U$ satisfying
an inequality (5.43), so $m_{H^{\frac12-a}}(L_U)$ equals $-\infty $,
and so does $m_{H^{\frac12-a}}(L)$.

By Theorem 5.8, $m(\wP)$ behaves like $m_{H^{\frac12-a}}(L)$, so $\wP$
is lower bounded if and only if $l_0$ is positive on $T^*(\partial\Omega
)\setminus 0$.\qed

\enddemo

Note that it is not the strict selfadjointness but just the weaker
condition that $l_0(x',\xi
')$ is  real and elliptic, that assures that $l_0$  can only take negative
values over full connected components of $\partial\Omega $. If
 $l_0(x',\xi ')$ is not required to be real, it  can take both
positive, negative and complex values over a connected component of
$\partial\Omega $.

\example{Example 5.11} For $(-\Delta )^{a}$ and related $x$-dependent
operators  $(-\Delta + \pmb c(x)\cdot \nabla +c_0(x))^a$ as considered
in \cite{G20}, the principal symbol of $S_{DN}$ ($=S_{DN_1}$) is $$
s_{DN}(x',\xi ')=-a|\xi '|.\tag5.44
$$
This holds since the principal symbol is the same as the one found for $(1-\Delta )^a$ in Section 2, cf.
 (3.33). Then for a Neumann-type condition (5.42), the operator
 $L=C-S_{DN}$ has principal symbol
$$
l_0(x',\xi ')=c_0(x',\xi ')+a|\xi '|;\tag5.45
$$
it is elliptic when $c_0(x',\xi ')\ne -a|\xi '|$ for all $x'$, all
$\xi '\ne 0$.

In particular, if $C$ is a first-order differential operator, say
$C=c_1(x')\partial_1$ with
symbol $ic_1(x')\xi _1$ in a local coordinate system where $\Omega $ is
represented by $\rnp$ (over a ball $B_1=\{|x|<1\}$), ellipticity holds
when $c_1(x')$ is real, for then $\operatorname{Re}l_0(x',\xi ')=a|\xi
'|$. If $c_1$ is complex, ellipticity holds when
$|\operatorname{Im}c_1(x')|<a$ (as noted in \cite{G18, Rem.\
6.5}).  Moreover, there is lower boundedness.

(The condition  $|\operatorname{Im}c_1(x')|<a$ is necessary for
ellipticity when $n\ge 3$; for $n=2$, the boundary is 1-dimensional
and values  $|\operatorname{Im}c_1(x')|>a$ can be allowed.)

\endexample

The papers \cite{G70}--\cite{G74} moreover discuss coerciveness ---
inequalities of the type (5.34), (5.43) --- and such an analysis is
certainly worth carrying out for fractional operators also. We leave
this for future efforts. The same goes for asymptotic eigenvalue
estimates (Weyl-formulas).

\example{Example 5.12} When $P$ is as in Theorem 5.8, one can also
consider the special Neumann-type condition
$$
\nu _1u=S_{DN_1}\gamma _0^{a-1}u;\tag5.46
$$
 in this case $L=0$ as an operator from $H^{-a+\frac12}(\partial\Omega
 )$ to  $H^{a-\frac12}(\partial\Omega )$, corresponding to $T$ being
 the zero operator from $Z$ to $Z$. This defines the Kre\u\i{}n-von Neumann extension
 $P_{\operatorname{Krein}}$ with domain 
$$
D(P_{\operatorname{Krein}})=D(\Pmi)\dotplus Z=\dot H^{2a}\dotplus Z^0_P.\tag5.47
$$
 It is selfadjoint with $m(P_{\operatorname{Krein}})=0$ and a lack of
 regularity of the functions in the domain.
\endexample

Under Assumption 4.2 with strong ellipticity
(4.1), $P_\gamma $ will not in general cases have positive lower bound. If
just $0\in \varrho (P_\gamma )$, as we have assumed all along, the
results on realizations of $P-\lambda $ in Section 6 below can be
used to analyse the realizations of $P+k$, where $k\in\R$ is
such that $m(P_\gamma )+k>0$.
Then we can infer from Theorem 6.6 and Theorem 6.7 that the analysis of lower
boundedness, given above, holds for $\wP+k$. It implies in particular:

\proclaim{Theorem 5.13} Let $P$ be symmetric, satisfying Assumption
{\rm 4.2} and {\rm (4.1)}. Let the
closed realization $\wP$ correspond to $L\colon X\to Y^*$ as in Theorem
{\rm 5.3}. Then
 $$
 m(\wP)>-\infty \iff X\subset Y\text{ and }m(L)>-\infty.\tag5.48
$$

When $\wP$ is selfadjoint elliptic, determined by a Neumann-type condition as
in Theorem {\rm 5.4}, the lower boundedness holds if and only if 
$l_0(x',\xi ')>0$ on $T^*(\partial\Omega )\setminus 0$.
\endproclaim

\example{Remark 5.14}  {\it Open ends.} Several aspects deserve to be
further developed:

1) Coerciveness and representations in terms of
sesquilinear forms (variational operators). This is worked out for differential operators in
\cite{G70}, \cite{G74}; the abstract results can also be implemented to
the present pseudodifferential cases.

2) Lower boundedness and coerciveness in cases where $P_\gamma $ is
not selfadjoint. This is treated abstractly in \cite{G74}, which
shows that the link (say when $V=W=Z$) is between lower bound estimates of $\wP$ and of
$T+Q_1$, where $Q_1$ is a fixed correction
term. In the interpretation to boundary value problems, $Q_1$
corresponds to a pseudodifferential operator $Q$ which is
defined from Dirichlet-to-Neumann operators associated with $P$, $P'$
and $P^r=\frac12(P+P')$, cf.\ \cite{G74, (7.3)}.

3) Eigenvalue estimates. The formulas will allow a study of
asymptotics of eigenvalues (in the style of Weyl formulas), both in
lower bounded cases and cases with an infinite negative spectrum.

There is an overview in \cite{G12, Sections 8.8, 8.9} on how
some these ideas are worked out in the case of differential operators;
this would be useful in similar developments for the fractional pseudodifferential situation.
 
As a comment to our general assumption that $0\in \varrho (P_\gamma )$, we observe that if $0$ is an eigenvalue for $P_\gamma $, there is a
 kernel and cokernel with the same finite dimension and some
 smoothness (details in
 \cite{G23}); it should be possible to generalize the present
 theory to a situation
 taking these spaces into account. 

\endexample

\subhead 6. Boundary problems with a spectral parameter \endsubhead

\subsubhead 6.1 Abstract theory \endsubsubhead

We shall also consider the case where $P$
 is replaced by $P-\lambda $ for a complex $\lambda \in \varrho
 (P_\gamma )$; this leads to information on resolvents. On the abstract
 level, the theory follows easily from the case without $\lambda $,
 and was worked out in \cite{G74}, \cite{BGW09}.

Let  $\lambda \in \varrho (P_\gamma )$.
\comment
(the resolvent set), it is of
interest to
apply the analysis to the parameter-dendent operators $\Pma-\lambda ,\Pma'-\bar\lambda $, where it gives
analogous results:
\endcomment
Denoting
 $$Z_\lambda =Z(\Pma-\lambda ), \quad Z'_{\bar\lambda }=Z(\Pma'-\bar\lambda ),\tag6.1$$
we have the decomposition (where $\pr^\lambda _\gamma = (P_\gamma
-\lambda )^{-1}(\Pma -\lambda )$)
$$
\aligned
D(\Pma)&=D(P_\gamma )\dot+ Z_\lambda ,  \quad u=u^\lambda _\gamma +u^\lambda _\zeta
=\pr^\lambda _\gamma u+\pr^\lambda _\zeta u,\text{ similarly}\\
D(\Pma')&=D(P_\gamma^* )\dot+ Z'_{\bar\lambda },  \quad
u=u^{\bar\lambda }_{\gamma '}+u^{\bar\lambda }_{\zeta '}
=\pr^{\bar\lambda }_{\gamma '}u+\pr^{\bar\lambda }_{\zeta '}u.
\endaligned
\tag6.2$$ 
%with a similar notation with primes for $P' -\bar\lambda $.
Theorem 5.2 gives in this situation:

\proclaim{Theorem 6.1} Let Assumption {\rm 5.1} hold.

 Let $\lambda \in \varrho (P_\gamma )$. For the operators
$\wP\in\Cal M_c$,  there is a 1--1 correspondence
$$
\wP -\lambda  \longleftrightarrow \cases T^\lambda \colon V_\lambda \to W_{\bar\lambda },\text{ closed, densely
defined}\\
\text{with }V_\lambda \subset Z_\lambda ,\; W_{\bar\lambda }\subset Z'_{\bar\lambda },\text{ closed subspaces.} \endcases
$$

  Here $D(T^\lambda )=\pr^\lambda _\zeta  D(\wP)$, $V_\lambda =\overline{D(T^\lambda )}$, $
W_{\bar\lambda }=\overline{\pr^{\bar\lambda }_{\zeta '} D(\wP^*)}$, and $D(\wP)$ consists of the functions $u\in D(\Pma)$ such
that $u^\lambda _\zeta\in D(T^\lambda )$ and
$$T^\lambda u^\lambda _\zeta=((P-\lambda )u)_{W_{\bar\lambda }}.\tag6.3$$
   
Moreover,
$Z(\wP-\lambda )=Z(T^\lambda )$, $R(\wP-\lambda )=R(T^\lambda
)+(H\ominus W_{\bar\lambda })$. In particular,
$\wP-\lambda \colon D(P_\gamma )\to H$ is bijective if and only if
$T^\lambda \colon D(T^\lambda )\to W_{\bar\lambda }$ is so, and when $\lambda \in \varrho (\wP)\cap \varrho (P_\gamma )$, 
$$(\wP-\lambda
)^{-1}=(P_\gamma -\lambda )
^{-1}+\inj_{V_\lambda  }(T^\lambda )^{-1}\pr_{W_{\bar\lambda }}.\tag6.4$$

\endproclaim
 
 This shows a Kre\u\i{}n resolvent formula for any 
$\wP\in\Cal M_c$ with $\varrho (\wP)\cap \varrho (P_\gamma )\ne \emptyset$. 

The relation between $T$ and $T^\lambda $ was determined in \cite{G74}
in the symmetric case, for real $\lambda $, and the proof given there
extends immediately to the general situation (as shown in \cite{BGW09}):
 
Let $\lambda \in \varrho (P_\gamma )$. Define the operators
$$
\aligned
E^\lambda &=\Pma (P_\gamma -\lambda )^{-1}=I+\lambda
(P_\gamma -\lambda )^{-1},\\%\text{ with inverse}\\
F^\lambda &=(\Pma-\lambda )P_\gamma ^{-1}  =I-\lambda P_\gamma ^{-1}.
\endaligned
\tag6.5
$$
They are bounded on $H$, and satisfy  $E^\lambda F^\lambda =F^\lambda
 E^\lambda =I$ on $H$, since $P_\gamma ^{-1}\Pma v=v=(P_\gamma
 -\lambda )^{-1}(\Pma -\lambda )v$ for $v\in D(P_\gamma )=D(P_\gamma
 -\lambda )$.
 Moreover, $E^\lambda $ maps $Z$ bijectively to $Z_\lambda $ with
 inverse $F^\lambda $.

\comment
[tvivlsomt]

Note also that since $P_\gamma ^{-1}$ and
 $(P_\gamma -\lambda )^{-1}$ are bounded from $\ol H^s(\Omega )$ to
 $H^{a(2a+s)}(\comega)$ for $s>-a-\frac12$

[hvor langt g\ae{}lder det med $\lambda $?]
\endcomment

%The formulas are valid also on $H$.
Similarly,
$E^{\prime\bar\lambda }=I+\bar\lambda (P^*_\gamma -\bar\lambda
)^{-1}$ maps $Z'$ to $Z'_{\bar \lambda }$ with inverse $
F^{\prime\bar\lambda }=I-\bar\lambda (P^*_\gamma )^{-1}$, and
$E^{\prime\bar\lambda }F^{\prime\bar\lambda }=F^{\prime\bar\lambda
}E^{\prime\bar\lambda }=I$ on $H$.
%$$and
%$$E^\lambda \colon  Z\simto Z_\lambda ,\quad E^{\prime\bar\lambda
%}\colon Z'\simto Z'_{\bar\lambda }.\tag6.14a$$ 

The operators $E^\lambda $ and
$E^{\prime\bar\lambda }$ restrict to 
homeomorphisms 
$$E^\lambda _V\colon  V\simto V_\lambda ,\quad E^{\prime\bar\lambda
}_W\colon W\simto W_{\bar\lambda },\tag6.6$$ 
  with inverses $F^\lambda _V$ resp.\ $F^{\prime\bar\lambda }_W$.
In particular, $D(T^\lambda )=E^\lambda _V D(T)$.

\proclaim{Theorem 6.2} \cite{G74},\cite{BGW09}
 With  $G^\lambda _{V,W}$ defined by
 $$
\aligned
&G^\lambda _{V,W}=-\pr_W\lambda E^\lambda \inj_{V },\text{ there holds}\\
&(E^{\prime\bar\lambda }_W)^* T^\lambda E^\lambda _V=T+G^\lambda
_{V,W}.
\endaligned
\tag6.7$$ 
 
  In other words, $T$ and $T^\lambda $ are related by the
commutative diagram
$$
\CD
V_\lambda     @<\sim<{E^\lambda _{V}} <  V    \\
@V  T^\lambda VV           @VV  T+G^\lambda _{V,W} V\\
W_{\bar\lambda }   @>\sim >(E^{\prime\bar\lambda }_W)^* >   W
\endCD \hskip2cm D(T^\lambda )=E^\lambda _V D(T).
 \tag6.8$$
\endproclaim

 The second
formula in (6.7) may equivalently be written:
$$
 T^\lambda =(F^{\prime\bar\lambda }_W)^*(T+G^\lambda
_{V,W})F^\lambda _V,\tag6.9
$$
from which we can find its inverse, when it is invertible, i.e.\ when
$\wP-\lambda $ is invertible (cf.\ Theorem 6.1).

\proclaim{Corollary 6.3} When $\lambda \in \varrho (P_\gamma )\cap
\varrho (\wP)$, $T^\lambda $ is invertible, and
$$
(T^\lambda )^{-1}=E^\lambda _V(T+G^\lambda
_{V,W})^{-1}(E^{\prime\bar\lambda }_W)^*.\tag6.10
$$
Hence
$$
(\wP-\lambda )^{-1}=(P_\gamma -\lambda )^{-1}+\inj_{V_\lambda }E^\lambda _V(T+G^\lambda
_{V,W})^{-1}(E^{\prime\bar\lambda }_W)^*\pr_{W_{\bar\lambda }}.\tag6.11
$$

\endproclaim

This gives a more detailed version of the Kre\u\i{}n resolvent formula
(6.4). Note that $G^\lambda _{V,W}$ is defined in a simple way from $V$, $W$ and
$\lambda $, and does not depend on $T$.

The operator families derived from $E^\lambda  $ are related to what was  called a
gamma-field in other works from the 1970's and onwards, as  a simple special case.

In the joint work with Brown and Wood \cite{BGW09} we moreover showed
how the study relates to studies
of boundary triples and $M$-functions by 
other researchers, in particular the study of Brown, Marletta, Naboko
and Wood \cite{BMNW08}, developed in the setting of Lyantze and
Storoch \cite{LS83}, and related to Malamud and Mogilevskii
\cite{MM02}.  
%(as referred to in the start af this section;  more references are given in
%\cite{BGW09}).

The $M$-function appearing in \cite{BMNW08} is closely related to  our
$(T^\lambda )^{-1}$ (see \cite{BGW09} for more details. We also refer
to the extensive bibliography in \cite{BGW09}.

\subsubhead 6.2 Application to fractional-order operators \endsubsubhead

In the application to concrete fractional-order problems, we have to
establish the continuity properties of the various ingredients (including Poisson-like operators) in the solvability formulas.
Here it must be noted that for a pseudodifferential  operator $P$ satisfying
 Assumption 4.1, $P-\lambda $ is {\it not} in the symbol
 space for $P$ when $\lambda \neq 0$, since a constant does not
 satisfy the homogeneity and parity requirements in Assumption 4.1, so
 the analysis of the associated Poisson-like operator $K^{a-1,\lambda}_D$ is not covered by Corollary 4.5.

\proclaim{Theorem 6.4}
Let $P$ satisfy Assumption {\rm 4.2}, and let $\lambda \in \varrho (P_\gamma )$.
The problem
$$
(r^+P-\lambda )u=f \text{ on }\Omega , \; \gamma _0^{a-1}u=\varphi
\text{ on }\partial\Omega ,\tag6.12
$$
 has a solution operator $\pmatrix R^{a-1,\lambda}_D& K^{a-1,\lambda}_D
 \endpmatrix$, where $R^{a-1,\lambda}_D=(P_\gamma -\lambda )^{-1}$, and
   $K^{a-1,\lambda}_D$ goes from a space of boundary values to the nullspace of $P-\lambda $.

Here
$$
(P_\gamma -\lambda )^{-1}\colon \ol H^t(\Omega )\to
H^{a(2a+t)}(\comega)\text{ for }-a-\tfrac12<t\le a.\tag6.13
$$
The operator $E^\lambda =I+\lambda (P_\gamma -\lambda )^{-1}$ satisfies
$$
E^\lambda \colon \ol H^t(\Omega )\simto \ol H^t(\Omega )\text{ for }-a-\tfrac12<
t\le a.\tag 6.14
$$
The operator $K^{a-1,\lambda }_D$ equals $E^\lambda K^{a-1}_D$,
%and $S^\lambda _{DN_1}=\nu _1K^{a-1,\lambda }_D$,
mapping
$$
%\aligned
K_D^{a-1,\lambda }\colon H^{t-a+\frac12}(\partial\Omega )\to \ol
H^t(\Omega )\text{ for }-a-\tfrac12< t<a-\tfrac12.
%S_{DN_1}^{\lambda }&\colon H^{t-a+\frac12}(\partial\Omega )\to
%H^{t-a-\frac12}(\partial\Omega )\text{ for }-a-\tfrac12<
%t<a-\tfrac12;
%text{ for }-a-\tfrac12< t<a-\tfrac12.
%\endaligned
\tag6.15
$$
%here $S_{DN_1}^{\lambda }$ is defined below in {\rm (6.20)}.
\endproclaim

\demo{Proof}
By assumption, $P_\gamma -\lambda $ is invertible in $L_2(\Omega
)$. That $u=(P_\gamma -\lambda )^{-1}f$, means that
$$
Pu=\lambda u+f \text{ on }\Omega , \quad \supp u\subset \comega
.\tag6.16
$$
When $u\in L_2(\Omega )$ and $f\in \ol H^t(\Omega )$ for some $t\in
(-a-\frac12,0]$, then $\lambda u+f\in \ol H^{t}(\Omega )$, so by the
regularity properties of the Dirichlet problem for $P$, $u\in
H^{a(2a+t)}(\comega)$. If  $f\in \ol H^t(\Omega )$ for some $t\in
[0,a]$, then  $\lambda u+f\in \ol H^{0}(\Omega )$, so $u\in
H^{a(2a)}(\comega)\subset \dot H^a(\comega)$. Thus in fact, $\lambda
u+f\in \ol H^{\min\{t,a\}}(\Omega )=\ol H^t(\Omega )$, and hence by
the regularity theory, $u\in H^{a(2a+t)}(\comega)$. This shows (6.13).

For $E^\lambda =I+\lambda (P_\gamma -\lambda )^{-1}$, we have since
$H^{a(2a+t)}(\comega)=\dot H^{2a+t}(\comega)$ for $t\in
(-a-\frac12,-a+\frac12)$ that the forward mapping property in (6.14) holds for such $t$. Moreover,
$(P_\gamma -\lambda )^{-1}$ is bounded from
$\ol H^a(\Omega )$ to $H^{a(3a)}(\comega)\subset H^{a(a)}(\comega)=
\dot
 H^a(\comega )$, so the forward mapping property in (6.14) holds for $t=a$. The remaining values of
 $t$ are included by interpolation.
\comment
$$
E^\lambda\colon \ol H^t 
$$
infer from
the boundedness of $(P_\gamma -\lambda )^{-1}$ from $L_2(\Omega )$ to itself
 and from   $\ol H^a(\Omega )$ to $H^{a(3a)}(\comega)\subset \ol
 H^a(\Omega )$ that $E_\lambda $ is bounded:
$$
E^\lambda \colon \ol H^t(\Omega )\to \ol H^t(\Omega ),\quad t\in [0,a].
$$
\endcomment
There is a similar proof for the inverse $F_\lambda $, so (6.14)
 follows.

For the last information, note that
$$
\gamma _0^{a-1}u=\gamma _0^{a-1}E^\lambda u\text{ for all }u\in D(\Pma),\tag6.17
$$
since $E^\lambda =I+\lambda (P_\gamma -\lambda )^{-1}$ and $\gamma
_0^{a-1}(P_\gamma -\lambda )^{-1}=0$. 
Recall that by the definition of $E^\lambda $, $z\in Z\iff E^\lambda
z\in Z_\lambda $; here they have the same boundary value:
$$
\gamma _0^{a-1}z=\gamma _0^{a-1}E^\lambda z \tag6.18
$$
by (6.17). For $\varphi \in H^{-a+\frac12}(\partial\Omega )$,
$$
z=K_D^{a-1}\varphi  \iff E^\lambda z=E^\lambda K_D^{a-1}\varphi,  
$$
so 
$$
K_D^{a-1,\lambda }=E^\lambda K_D^{a-1}\text{ on } H^{-a+\frac12}(\partial\Omega ).\tag6.19
$$
This shows that $K_D^{a-1,\lambda }$ equals $E^\lambda K_D^{a-1}$ and maps
$H^{-a+\frac12}(\partial\Omega )$ into $L_2(\Omega )$ with range $Z_\lambda $.

From Theorem 4.4 we have the continuity of $K_D^{a-1}\colon
H^{t-a+\frac12}(\partial\Omega )\to H^{(a-1)(t)}(\comega) \text{ for
}t>a-\tfrac32$; this can be used together with (6.14) and the fact
that $H^{(a-1)(t)}(\comega)=\dot H^t(\comega)$ when $t\in
(a-\frac32,a-\frac12)$ to see that $K_D^{a-1,\lambda }$ has the
continuity in (6.15).
\qed
%Composition with $\nu _1$ gives the asserted continuity of $S^\lambda _{DN_1}$.

\enddemo

%Before continuing the analysis of the role of $L^\lambda $,
We also need to
extend the considerations on Dirichlet-to-Neumann operators and the
modified Green's formula (4.39) to the $\lambda $-dependent case. This
is straightforward when we use the mapping property (6.15): % for $t=0$:

Under Assumption 4.2, introduce for $\lambda \in \varrho (P_\gamma )$:
$$
\aligned
S^\lambda _{DN}&=\gamma _1^{a-1}K^{a-1,\lambda}_D ,\quad S^\lambda
_{DN_1}=s_0S^{\lambda }_{DN}\\
S^{\prime\bar\lambda }_{DN}&=\gamma _1^{a-1}K^{\prime ,a-1,\bar\lambda}_D ,\quad S^{\prime\bar\lambda}
_{DN_1}=\ol s_0S^{\prime\bar\lambda }_{DN}+\Cal B,
\endaligned\tag6.20
$$
where $K^{\prime,a-1,\bar\lambda}_D$ is the operator analogous to
$K^{a-1,\lambda}_D$ for $P'-\bar\lambda $, and the formulas are the appropriate
variants of (4.36)ff. It follows from (6.15) that they are all continuous from $H^{t-a+\frac12}(\partial\Omega )$
to $H^{t-a-\frac12}(\partial\Omega )$ for  $-a-\tfrac12<
t<a-\tfrac12$.

Introduce the reduced Neumann
trace operaors
$$
\Gamma ^\lambda =  \nu _1-S^\lambda _{DN_1}\gamma _0^{a-1},\quad \Gamma^{\prime\bar\lambda } =  \nu '_1-S^{\prime\bar\lambda }_{DN_1}\gamma _0^{a-1}.
\tag6.21
$$
Then Theorem 4.9 generalizes to:

\proclaim{Theorem 6.5} Under assumptions as in Theorem {\rm 4.9}, when
$\lambda \in \varrho (P_\gamma )$,
the $\lambda $-dependent  reduced Neumann trace operators $\Gamma ^\lambda $  and $\Gamma ^{\prime\bar\lambda }$ satisfy
%  $\Gamma $ on $D(\Pma)$ by 
$$
\aligned
\Gamma ^\lambda &= \nu _1-S^\lambda _{DN_1}\gamma _0^{a-1}= \nu
_1(P_\gamma -\lambda )^{-1}(\Pma -\lambda )
\colon D(\Pma)\to  H^{a-\frac12}(\partial\Omega  ),\\
\Gamma ^{\prime\bar\lambda }&= \nu '_1-S^{\prime\bar\lambda }_{DN_1}\gamma _0^{a-1}= \nu '_1(P^*_\gamma -\bar\lambda )^{-1}(\Pma'-\bar\lambda )
\colon D(\Pma')\to  H^{a-\frac12}(\partial\Omega  );
\endaligned
\tag6.22
$$
they are  continuous and surjective, and vanish on $Z^\lambda $ resp.\ $Z^{\prime\bar\lambda }$.
Moreover there holds the  modified Green's formula: 
$$(( P-  \lambda )u,v)-(u, (P'-\bar\lambda )v)=\ang{\Gamma^\lambda  u,\gamma _0^{a-1}v}_{a-\frac12,-a+\frac12}-\ang{\gamma _0^{a-1}u,
\Gamma ^{\prime\bar\lambda }v}_{-a+\frac12,a-\frac12}, \tag6.23$$
valid for all $u\in D(\Pma)$,  $v\in D(\Pma')$.
In particular,
$$( (Pu-\lambda ),z)=\ang{\Gamma ^\lambda u,\gamma _0^{a-1}z}_{a-\frac12,-a+\frac12},\text{ when }u\in
D(\Pma), \; z \in Z^{\prime\bar\lambda }.\tag6.24
$$
\endproclaim

Now turn to the interpretation of realizations of $\Pma-\lambda $.
In compliance with the more abstract notation introduced in (5.9)ff.,
$\gamma _0^{a-1}$ induces the operator
$$
\gamma _{Z_\lambda }\colon Z_\lambda \simto
H^{-a+\frac12}(\partial\Omega )\text{ with inverse }\gamma _{Z_\lambda
}^{-1};\text{ here }\inj_{Z_\lambda }\gamma _{Z_\lambda }^{-1}= K_D^{a-1,\lambda }.\tag6.25
$$
Similar observations for $P'$.

For closed subspaces $V\subset Z$ and $V_\lambda =E^\lambda V\subset
Z_\lambda $, note that (6.18) holds and 
$$
\gamma _0^{a-1}V=\gamma _0^{a-1}V_\lambda =X,\tag6.26
$$
leading to  {\it the same} closed subspace $X$ of $H^{-a+\frac12}(\partial\Omega )$. 
We denote the
restriction of $\gamma _0^{a-1}$ to $V_\lambda $ by $\gamma
_{V_\lambda }$ as in
(5.10).
There is a similar notation for $Y=\gamma _0^{a-1}W=\gamma _0^{a-1}W_{\bar\lambda }$,
when $W\subset Z'$, $W_{\bar\lambda }=E^{\prime\bar\lambda }W
\subset Z'_{\bar \lambda }$.
We also use the notation (5.11) in the $\lambda $-dependent case, writing
the operator as $K^\lambda _{\gamma
  ,X}$, with a similar definition of $K^{\prime\bar\lambda} _{\gamma
  ,Y}$.

In the same way as Theorem 5.2 implies Theorem 5.3 when the operator
$T\colon V\to W$ is carried over to $L\colon X\to Y^*$, Theorem 6.1
implies the following theorem for the situation where $P$ is replaced
by $P-\lambda $ and $T,L$ are replaced by their $\lambda $-dependent counterparts:

\proclaim{Theorem 6.6} Let $P$ satisfy Assumption {\rm 4.2}, and let $\lambda \in \varrho (P_\gamma )$.
There is a {\rm 1--1} correspondence between the
    operators $\wP-\lambda $, $\wP \in {\Cal M_c}$, and the closed densely defined
operators $L^\lambda \colon X\to Y^*$,
   where $X$ and $Y$ are closed subspaces of $H^{-a+\frac12}(\partial\Omega )$, such that
   $\wP-\lambda $ corresponds to $L^\lambda \colon X\to Y^*$ if and only if
$
D(\wP-\lambda )$ ($=D(\wP) $) consists of the functions in $ D(\Pma)$ for which 
$$
\gamma _0^{a-1} u\in D(L^\lambda ),\quad \inj_Y^*\nu _1 u= (L^\lambda +\inj_Y^*S^\lambda _{DN_1})\gamma _0^{a-1}u. \tag 6.27
$$

In this correspondence, $ X=\overline{\gamma _0^{a-1} D(\widetilde P)}$,
$Y=\overline{\gamma _0^{a-1} D(\widetilde P^*)}$, and 
 $(\wP-\lambda )^*$ corresponds analogously to $(L^\lambda )^*\colon Y\to X^*$.
Here $Z(\wP-\lambda )=\inj_{V_\lambda }\gamma _{V_\lambda }^{-1}Z(L^\lambda )$;,
 $R(\wP-\lambda )=\gamma _{W_{\bar\lambda }}^*R(L^\lambda )+(H\ominus
W_{\bar\lambda })$.

The operator
$\wP-\lambda $ is bijective if and only if $L^\lambda $ is so, and then 
$$
\aligned (\wP-\lambda )^{-1}&=(P_\gamma -\lambda )
^{-1}+\inj_{V_\lambda  }\gamma _{V_\lambda }^{-1}(L^\lambda
)^{-1}\gamma _{W_{\bar\lambda }}^*\pr_{W_{\bar\lambda }}\\
&=(P_\gamma -\lambda )^{-1}+K^\lambda _{\gamma ,X}(L^{\lambda
})^{-1}(K^{\prime\bar\lambda }_{\gamma ,Y})^*.
\endaligned
\tag6.28$$
\endproclaim

Note that $$
\aligned
D(L)&=\gamma _0^{a-1}D(\wP)=\gamma _0^{a-1}D(\wP-\lambda
)=D(L^\lambda),\\
X&=\overline {D(L^\lambda )}=\ol{D(L)}\text{ in
}H^{-a+\frac12}(\partial\Omega ),
\endaligned
\tag6.29
$$
with similar formulas for $D(L^*)$, $D((L^\lambda )^*)$ and $Y$.

The formula  corresponding to (5.12)  is here
%In the proof, a given closed, densely defined $T^\lambda \colon V_\lambda \to W%_{\bar\lambda }$ is carried over to a closed, densely 
%defined operator $L^\lambda \colon  X\to
%Y^*$ by the  definition
$$
L^\lambda =(\gamma _{W_{\bar\lambda }}^{-1})^*T^\lambda \gamma
_{V_\lambda }^{-1}.
%\quad D(L^\lambda )=\gamma _{V_\lambda } D(T^\lambda ),
\tag6.30
$$
To relate this to the original situation with $\lambda =0$, we observe
(cf.\ (6.8), (6.9)) that the operators are connected by
$$
\CD
V     @>\sim>{E^\lambda _{V}} >V _\lambda     @>\sim>  \gamma _{V_\lambda }  >    X\\
@V  T+G^\lambda _{V,W} VV @VT^\lambda VV           @VV  L^\lambda   V\\
 W @>\sim>(F^{\prime\bar\lambda }_{W})^* >  W_{\bar\lambda }
@>\sim>(\gamma _{W_{\bar\lambda }}^*)^{-1} >   Y^*\endCD \tag6.31
$$ 
The horizontal maps compose as 
$\gamma _{V_\lambda }E^\lambda _V=\gamma _V$, $(\gamma _{W_{\bar\lambda }}^*)^{-1}(F^{\prime\bar\lambda }_{W})^*=(\gamma _{W}^*)^{-1}$,
so
$$   L^\lambda =(\gamma _{W}^*)^{-1}(T+G^\lambda _{V,W})\gamma _V^{-1}. 
\tag6.32$$

Another observation is that
since $D(\wP-\lambda )=D(\wP)$, this set is at the same time defined
by (6.27) and by the boundary condition
$$
\inj_Y^*\nu _1u=(L +\inj_Y^*S_{DN_1})\gamma _0^{a-1}u\text{ for }\gamma
_0^{a-1}u\in D(L),
$$ cf.\ Theorem 5.3, $D(L)=D(L^\lambda )$. Therefore we have that
$$L^\lambda +\inj_Y^*S^\lambda _{DN_1}=L +\inj_Y^*S_{DN}\text{ on
}D(L),
$$ so we can conclude that
$$
 L^\lambda =L+\inj_Y^*(S_{DN_1}-S^\lambda _{DN_1})\text{ on }D(L).\tag6.33
$$
The last formula is convenient, since $S_{DN_1}-S^\lambda _{DN_1}$ can be shown to be {\it bounded} from
$H^{-a+\frac12}(\partial\Omega )$ to $H^{a-\frac12}(\partial\Omega )$:

\proclaim{Theorem 6.7} Let $P$ satisfy Assumption {\rm 4.2}, and let
$\lambda \in \varrho (P_\gamma )$. The operator $S^\lambda _{DN_1}-S
_{DN_1}$ satisfies
$$
S^\lambda _{DN_1}-S_{DN_1}=s_0\gamma _1 ^{a-1}\lambda (P_\gamma
-\lambda )^{-1}K_D^{a-1};\tag 6.34
$$
it maps $H^{s-a+\frac12}(\partial\Omega )$ continuously into $H^{s+a-\frac12}(\partial\Omega )$
for
$s\in (-a+\tfrac12, a-\frac12)$. In particular, it is bounded from $H^{-a+\frac12}(\partial\Omega )$ to $H^{a-\frac12}(\partial\Omega )$.

\endproclaim
 
\demo{Proof}
By (6.19),
$$
S^\lambda _{DN_1}-S_{DN_1}=s_0\gamma _1^{a-1}(E^\lambda K_D^{a-1}-K_D^{a-1})=
s_0\gamma _1 ^{a-1}\lambda (P_\gamma -\lambda )^{-1}K_D^{a-1}
$$
on $H^{-a+\frac12}(\partial\Omega )$. Here by (4.16), (6.13),
$$
\aligned
K_D^{a-1}&\colon
 H^{s-a+\frac12}(\partial\Omega )\to H^{(a-1)(s)}(\comega) \text{ for
}s>a-\tfrac32,\\
(P_\gamma -\lambda )^{-1}&\colon \ol H^s(\Omega )\to
H^{a(2a+s)}(\comega)\text{ for }-a-\tfrac12<s\le a.
\endaligned
$$
The space $H^{(a-1)(s)}(\comega)$ equals $\dot H^s(\comega )$ when
$s\in (a-\frac32,a-\frac12)$, so then a fortiori, $K_D^{a-1}$ ranges
in $\ol H^s(\Omega )$. The latter space is mapped by $(P_\gamma
-\lambda )^{-1}$ into $H^{a(2a+s)}(\comega)\subset
H^{(a-1)(2a+s)}(\comega)$, where $\gamma _1^{a-1}$ maps the space into
$H^{s+a-\frac12}(\partial\Omega )$ by (2.9) when $s>-a+\frac12$.\qed

\enddemo

\proclaim{Corollary 6.8} For the (generally unbounded) operators $L\colon X\to Y^*$ and
$L^\lambda \colon X\to Y^*$ corresponding to the same realization
$\wP$, $L^\lambda -L$ is bounded from $X$ to $Y^*$. 
\endproclaim
\demo{Proof}This is seen from (6.33), using that $S^\lambda
_{DN_1}-S_{DN_1}$ is bounded from  $H^{-a+\frac12}(\partial\Omega )$ to $H^{a-\frac12}(\partial\Omega )$.\qed
\enddemo

\subsubhead 6.3 Other extension theories \endsubsubhead

As mentioned earlier, there exist other theories analysing operators
beween the maximal and minimal operators associated with an elliptic
differential operator, some are called ``boundary triples
theories''. They can surely also be generalized to the present
pseudodifferential situation. Abstract theories are available, and
the concrete interpretation to fractional-order pseudodifferential
operators $P$ as in Section 4 will rely on applying the explicit
formulas (in particular Green's formulas) and mapping properties
developed there.

This holds for the theory formulated in terms of $M$-functions as in
\cite{LS83}, \cite{MM02}, \cite{BMNW08}, where the transition between
the present formulation and the formulation in terms of boundary
triples and $M$-functions is explained in detail in \cite{BGW09}. It seems
likely to be useful also
for the framework developed by Behrndt and coauthors in several papers, e.g.\ with
Langer \cite{BL12}, and a book with
 Hassi and  de Snoo
\cite{BHS20}. See also the book of Derkach and Malamud \cite{DM25}
(translated from a Russian version 2017) for a comprehensive treatment
of extension theories aimed at differential operators.

A key observation shown in
\cite{BGW09} on the connection between our theory and that of
\cite{BMNW08}, is that their $M$-function $M_B(\lambda )$ is in a
sense equivalent to our function $(T^\lambda )^{-1}$ (hence to $(L^\lambda )^{-1}$), in situations where
there is invertibility.

To restrict the volume of the present paper, we refrain from giving further details on these
observations here.
Let us just mention that a related connection can be noticed in the
early development: One of the ways in which
the treatment in \cite{G68} differs from that of  Vishik
\cite{V52} is that \cite{G68} 
describes {\it all} closed realizations $\wP$ in terms of operators $T\colon V\to
W$, whereas \cite{V52} described those realizations that have closed range
(called normally solvable)  in terms of operators going in the opposite
direction than $T$.

\enddocument